\documentclass[11pt,a4paper]{amsart}
\usepackage[margin=1.1in]{geometry}
\usepackage{amsmath,amssymb,amsthm}
\usepackage{graphicx}
\usepackage{xcolor}
\usepackage[colorlinks=true,linkcolor=blue!60!black,citecolor=blue!60!black,urlcolor=blue!60!black]{hyperref}
\usepackage[expansion=false]{microtype}
\theoremstyle{plain}
\newtheorem{theorem}{Theorem}[section]
\newtheorem{proposition}[theorem]{Proposition}
\newtheorem{lemma}[theorem]{Lemma}
\newtheorem{corollary}[theorem]{Corollary}
\theoremstyle{definition}
\newtheorem{definition}[theorem]{Definition}
\newtheorem{example}[theorem]{Example}
\theoremstyle{remark}
\newtheorem{remark}[theorem]{Remark}

\newcommand{\CH}{\mathrm{CH}}
\newcommand{\HX}{\mathrm{H}}

\newcommand{\Per}{\operatorname{Per}}
\newcommand{\Crit}{\operatorname{Crit}}

\newcommand{\id}{\mathrm{id}}

\newcommand{\R}{\mathbb{R}}
\newcommand{\Z}{\mathbb{Z}}

\newcommand{\C}{\mathbb{C}}
\newcommand{\T}{\mathbb{T}}
\newcommand{\I}{I}
\newcommand{\Sone}{S^{1}}

\title{On the number of topological conjugacies between Devaney chaotic maps}
\author[Jauda]{Jauda P P$^{1,3}$}
\address{$^{1}$Department of Mathematics, Rajagiri School of Engineering and Technology, Kerala, India}
\email{jaudapp@gmail.com}
\thanks{Corresponding author: Vinod Kumar P B, \texttt{vinodkumarpb@mgits.ac.in}}

\author[Vinod Kumar]{Vinod Kumar P B$^{2,3}$}
\address{$^{2}$Department of Mathematics, Muthoot Institute of Technology and Science, Kochi, Kerala, India}
\email{vinodkumarpb@mgits.ac.in}
\address{$^{3}$A P J Abdul Kalam Technological University Kerala, India}
\date{}

\begin{document}

\begin{abstract}
For continuous maps $f$ and $g$ of a metric space $(X,d)$ let $[f,g]$ be the set of all homeomorphisms $h$ of $X$ with $h\circ f=g\circ h$. We ask which cardinalities $|[f,g]|$ occur when $f$ and $g$ are Devaney chaotic maps of $X$.  On the interval and on the real line the number of conjugacies between two chaotic maps is $0$ or $1$ or $2$ or infinite.  On the circle every natural number occurs. For every degree $d$ and every divisor $k$ of $d-1$ we construct chaotic circle maps of degree $d$ with cyclic centraliser of order $k$ and with dihedral centraliser of order $2k$ and we show that for $d\neq1$ no other finite centralisers occur among piecewise monotone maps of degree $d$. We also study the sets of pairs of chaotic maps with a prescribed number of conjugacies as subsets of the square of the space of chaotic maps. We describe them completely for unimodal maps and for circle coverings. 
\end{abstract}

\maketitle


\section{Introduction}\label{sec:intro}

Two continuous maps $f$ and $g$ of a metric space $(X,d)$ are topologically conjugate when there is a homeomorphism $h$ of $X$ with $h\circ f=g\circ h$. Such an $h$ is a conjugacy from $f$ to $g$. Conjugate maps have the same dynamics. A conjugacy transports orbits to orbits and periodic points to periodic points and dense orbits to dense orbits. Conjugacy is the basic equivalence relation of topological dynamics and the problem of deciding when two maps are conjugate is the conjugacy problem. This paper asks a different question. Once two Devaney chaotic maps are known to be conjugate how many conjugacies are there? The question is natural and the answer is surprisingly structured. We write $[f,g]$ for the set of all conjugacies from $f$ to $g$ and we ask which cardinalities $|[f,g]|$ can occur when $f$ and $g$ are chaotic maps of a given space.

The textbook example is the tent map $T(x)=1-|2x-1|$ and the logistic map $L(x)=4x(1-x)$ on $[0,1]$. They are conjugated by $h(x)=\sin^{2}(\pi x/2)$. See Devaney \cite{D}. It is part of the folklore that this $h$ is the only conjugacy from $T$ to $L$. The fact is rarely stated and when it is stated the reason is usually extracted from the formulas. The reason has nothing to do with the formulas. A second conjugacy $h'$ would produce the symmetry $h^{-1}h'$ of the tent map. A symmetry permutes the fibres of $T$ and only the point $1$ has a single preimage. So the symmetry fixes $1$ and then $1/2$ and $0$. A homeomorphism of the interval fixing both end points is increasing and an increasing homeomorphism that permutes each of the finite sets $T^{-k}(1/2)$ fixes them pointwise. These sets are dense. So the symmetry is the identity. This argument is given in full in Proposition~\ref{prop:tent-logistic} and it contains the three ideas on which the paper rests. (i)Symmetries permute fibres, (ii)The order structure of the space restricts symmetries and (iii) A symmetry that fixes a dense set is trivial.

The first general observation is algebraic. The set $[f,g]$ is either empty or a coset of the centraliser $C(f)=[f,f]$ of $f$ in the homeomorphism group $\HX(X)$. So $|[f,g]|$ is $0$ or $|C(f)|$ and a finite positive number of conjugacies is the order of a finite subgroup of $\HX(X)$. This subgroup acts freely on the dense set of transitive points of $f$. These two facts already decide the interval. A finite group of homeomorphisms of an interval has order at most $2$ because an increasing homeomorphism of finite order is the identity. So two chaotic interval maps have $0$ or $1$ or $2$ or infinitely many conjugacies. The values $0$ and $1$ and $2$ occur. The same holds on the real line and on every interval of the real line.

The circle is completely different. The map $z\mapsto z^{d}$ commutes with the rotations by the $(d-1)$-th roots of unity and with complex conjugation. So it has $2|d-1|$ symmetries and every map conjugate to it has exactly $2|d-1|$ conjugacies to it. We show that this example is typical in the following precise sense. For a piecewise monotone chaotic circle map of degree $d$ with $m$ local maxima the orientation-preserving symmetries form a cyclic group of order $k$ dividing both $m$ and $d-1$ and the full symmetry group is cyclic of order $k$ or dihedral of order $2k$. Conversely for every degree $d$ and every divisor $k$ of $d-1$ both groups occur. For degree $1$ every $k$ is a divisor of $d-1=0$ and so every natural number is the number of conjugacies between two chaotic circle maps. The constructions lift a rigid base map or a base map with one reflection through the $k$-fold covering $x\mapsto kx$ of the circle. Lifting multiplies the symmetries by the deck group and the problem is to show that nothing else appears. This is done by descending symmetries to the base map. The base maps are explicit piecewise linear maps with one local maximum whose rigidity is proved by counting fixed points on two arcs that a reversing symmetry would have to exchange.

The same ideas apply to spaces built from intervals. On the disjoint union of $n$ intervals every chaotic map cyclically permutes the intervals and we obtain the complete list of finite numbers of conjugacies. It consists of the divisors $k$ of $n$ and their doubles $2k$. On the $n$-od the number $n$ occurs. For a space $Y$ with a suitable chaotic map $g$ the disjoint union of $n$ copies of $Y$ carries a chaotic map whose centraliser is exactly $C(g)\times\Z_n$.

We then turn to the question for which spaces every natural number occurs. A necessary condition is that the homeomorphism group contains finite subgroups of every order whose nontrivial elements have nowhere dense fixed point sets. Among finite graphs this condition holds only for the circle. On a finite graph with a branch point or an end point every homeomorphism of finite order has order bounded by a constant depending on the graph. On closed orientable surfaces of genus at least two the Hurwitz bound $84(g-1)$ limits the number of conjugacies. 

The last part of the paper studies the sets $[n]_X$ of pairs $(f,g)$ of chaotic maps with exactly $n$ conjugacies as subsets of the space $\CH(X)\times CH(X)$, where $CH(X)$ is the space of Devaney chaotic maps with the uniform topology. The set $[0]_X$ is the complement of the conjugacy relation. We show that $[0]_X$ is dense if and only if no conjugacy class has interior and that the conjugacy relation is dense if and only if the conjugation action is topologically transitive. A continuous conjugacy invariant that is nowhere locally constant makes every $[n]_X$ with $n\ge1$ nowhere dense. When $\CH(X)$ is a Polish space the theorem of Kuratowski and Ulam relates the Baire category of $[0]_X$ to the category of the individual conjugacy classes. For chaotic unimodal maps the classification by entropy gives a complete description. The set $[1]$ is the closed nowhere dense set of pairs of equal entropy and $[0]$ is its open dense complement. For circle coverings every nonempty $[n]$ is open and closed. For piecewise monotone circle maps every $[n]$ is nonempty but no $[n]$ with $n\ge3$ is dense. The set $[\infty]$ contains all pairs of conjugate chaotic homeomorphisms and is stable under iteration and products.

 The notion of chaos used here is Devaney's \cite{D}. The redundancy of the sensitivity condition was established by Banks and Brooks and Cairns and Davis and Stacey \cite{BBCDS}. The development of the theory of chaos in topological dynamics is surveyed by Li and Ye \cite{LY16} and the role of dense periodicity is discussed by Dzul-Kifli and Good \cite{DG15}. Topological transitivity is surveyed by Kolyada and Snoha \cite{KS}. On the interval transitivity implies Devaney chaos by Block and Coppel \cite{BC} and Barge and Martin \cite{BM}. The structure of transitive interval maps is treated in the monographs of Block and Coppel \cite{BC} and de Melo and van Strien \cite{MS} and Ruette \cite{Ru}. The conjugacy problem for piecewise monotone interval maps is governed by the kneading theory of Milnor and Thurston \cite{MT} and by Parry's theorem that transitive piecewise monotone maps are conjugate to maps of constant slope \cite{Pa}. The constant slope model is unique by Shultz \cite{Sh07} who extended a theorem of Block and Coven \cite{BCov87}. This uniqueness is the same as the triviality of increasing symmetries of transitive piecewise monotone maps. See also Alsed\`a and Misiurewicz \cite{AM} and Malek and Roth \cite{MR}. The continuity of entropy on unimodal maps is due to Misiurewicz \cite{Mi} and Misiurewicz and Szlenk \cite{MSz}. On the circle the classification of expanding maps is Shub's theorem \cite{S} and the classification of periodic homeomorphisms goes back to Ker\'ekj\'art\'o. See Constantin and Kolev \cite{CK} and Katok and Hasselblatt \cite{KH}.

Counting conjugacies is the same as computing centralisers. Centralisers of dynamical systems have been studied mostly in the smooth category. Smale asked whether a generic diffeomorphism has trivial centraliser \cite{Sm}. Walters \cite{Wa70} proved that expansive homeomorphisms have discrete centralisers. Rocha and Varandas \cite{RV18} observed that the set of conjugacies between two conjugate diffeomorphisms is homeomorphic to the centraliser and used this to study uniqueness of conjugacies close to the identity for structurally stable diffeomorphisms. Kopell \cite{Ko} treated commuting diffeomorphisms of the interval and the circle. Palis and Yoccoz \cite{PY} proved rigidity of centralisers for hyperbolic systems. Bonatti and Crovisier and Wilkinson \cite{BCW} answered Smale's question in the $C^{1}$ topology. Recent work includes the computation of topological centralisers of perturbations of toral automorphisms by Petkovi\'c \cite{Pet26} and the construction of analytic circle maps with trivial centralisers by Avila and Cheraghi and Eliad \cite{ACE22}. In symbolic dynamics the centraliser of a shift is its automorphism group. Hedlund \cite{H} showed that automorphisms are sliding block codes and computed the automorphism group of the one-sided full $2$-shift. Boyle and Lind and Rudolph \cite{BLR} showed that the automorphism group of a mixing shift of finite type contains every finite group. Boyle and Franks and Kitchens \cite{BFK} treated one-sided shifts of finite type and this was continued by Bleak and Cameron and Olukoya \cite{BCO21} and by Bleak and Olukoya \cite{BO23}. The stabilised automorphism group $\bigcup_k\operatorname{Aut}(\sigma^{k})$ was introduced by Hartman and Kra and Schmieding \cite{HKS22} and studied by Schmieding \cite{Sch22} and Salo \cite{Sal23} and Espinoza and Jones-Baro \cite{EJ24} and Epperlein and Schmieding \cite{ES24} and Salo and Schmieding \cite{SS25}. Brix and Bruce \cite{BB26} showed that the automorphism group determines a mixing shift of finite type up to flip conjugacy. Boyle \cite{Bo08} lists open problems in this area. Trujillo and Ulcigrai \cite{TU23} studied the regularity of conjugacies between interval exchange maps. 

None of these works asks which numbers of conjugacies can occur between chaotic maps of a given space and none considers the sets of pairs with a prescribed number of conjugacies. The conjugacy problem itself is known to be hard. Williams \cite{Wi} reduced it for shifts of finite type to strong shift equivalence and Kim and Roush \cite{KR} disproved the shift equivalence conjecture. Foreman and Rudolph and Weiss \cite{FRW} showed that the measure-theoretic conjugacy problem has maximal descriptive complexity. The general framework of Borel reducibility is developed by Becker and Kechris \cite{BK} and Gao \cite{Ga}. Our descriptive results on the sets $[n]_X$ use the standard theory of Polish spaces from Kechris \cite{Ke} and the theorem of Effros \cite{Ef} on orbits of Polish group actions.

We now state the main results. For a metric space $X$ let $\CH(X)$ be the set of Devaney chaotic continuous maps on $X$ and let $N(X)$ be the set of cardinalities $|[f,g]|$ with $f,g\in\CH(X)$.

\begin{theorem}\label{thm:main1}
Let $X$ be a compact metric space and $f,g\in\CH(X)$. Then $[f,g]$ is empty or a closed coset of $C(f)$ homeomorphic to $C(f)$. The sets $[f,g]$ with $g$ ranging over the conjugates of $f$ partition $\HX(X)$. The set $[f,g]$ is never dense unless $f$ commutes with every homeomorphism and it is nowhere dense whenever $C(f)$ is countable and $\HX(X)$ is uncountable. If $G\le C(f)$ is a finite group acting freely then the quotient map $\bar f$ on $X/G$ is chaotic and $N_{C(f)}(G)/G$ embeds into $C(\bar f)$.
\end{theorem}

Theorem~\ref{thm:main1} answers the question whether every homeomorphism of $X$ is a conjugacy between chaotic maps. The answer is yes as soon as $X$ carries one chaotic map. It also shows that the topological properties of $[f,g]$ are those of the closed subgroup $C(f)$ and Section~\ref{sec:topology} works them out one by one.

\begin{theorem}\label{thm:main2}
Let $J$ be an interval of the real line. Then $N(J)\subseteq\{0,1,2,\infty\}$. On $[0,1]$ the values $0$ and $1$ and $2$ occur. On the disjoint union of $n$ copies of $[0,1]$ the finite elements of $N$ are exactly the divisors of $n$ and their doubles.
\end{theorem}

\begin{theorem}\label{thm:main3}
Let $d$ be an integer and $k\ge1$ a divisor of $d-1$ where every $k$ is allowed when $d=1$. There are piecewise monotone chaotic circle maps of degree $d$ with centraliser cyclic of order $k$ and others with centraliser dihedral of order $2k$. For $d\neq1$ no other finite groups occur as centralisers of piecewise monotone chaotic maps of degree $d$. In particular $N(S^{1})$ contains every natural number.
\end{theorem}

\begin{theorem}\label{thm:main4}
Among finite graphs the circle is the only one on which every natural number is the number of conjugacies between two chaotic maps. For every compact metric space $X$ the set $[0]_X$ is dense in $\CH(X)^{2}$ if and only if no conjugacy class has nonempty interior in $\CH(X)$.
\end{theorem}

The paper is organised as follows. In Section~\ref{sec:prelim}, the definitions and results of the literature used in this paper are given. The coset structure, the reduction to finite subgroups, the descent and product principles for general metric spaces are studied in  Section~\ref{sec:coset}. In Section~\ref{sec:symmetries}, symmetries of piecewise monotone maps of the interval and of the circle are proved. Section~\ref{sec:topology} completes the proof of Theorem~\ref{thm:main1} by determining the topological properties of the sets $[f,g]$. Section~\ref{sec:interval} treats the interval and the spaces built from it and proves Theorem~\ref{thm:main2}. Theorem~\ref{thm:main3} is proved in Section~\ref{sec:circle}  . Section~\ref{sec:sets} studies the sets $[n]_X$ and proves Theorem~\ref{thm:main4}. 

\section{Preliminaries}\label{sec:prelim}

In this section, definitions and the results from the literature that are used in this paper are listed. 

\begin{definition}\label{def:spaces}
A metric space $(X,d)$ is always assumed to have infinitely many points. $C(X,X)$ denotes the set of continuous self-maps of $X$ with the uniform metric $D(f,g)=\sup_{x\in X}d(f(x),g(x))$ and $\HX(X)$ denotes the group of homeomorphisms of $X$ with the same metric. For a compact $X$ the composition $(f,g)\mapsto f\circ g$ is jointly continuous on $C(X,X)$ and the inversion is continuous on $\HX(X)$ and $C(X,X)$ is a complete separable metric space and $\HX(X)$ is a Polish group \cite{Ke}.
\end{definition}

\begin{definition}\label{def:chaos}
A continuous map $f\colon X\to X$ is topologically transitive if for all nonempty open sets $U$ and $V$ there is $n\ge0$ with $f^{n}(U)\cap V\neq\emptyset$. A point $x$ is transitive if its orbit $\{f^{n}(x):n\ge0\}$ is dense. The map $f$ is topologically mixing if for all nonempty open $U$ and $V$ there is $N$ with $f^{n}(U)\cap V\neq\emptyset$ for all $n\ge N$. It is locally eventually onto if for every nonempty open $U$ there is $n$ with $f^{n}(U)=X$. The map $f$ is Devaney chaotic if it is topologically transitive and its periodic points are dense. We write $\CH(X)$ for the set of Devaney chaotic maps on $X$. A map $f$ of a compact metric space is positively expansive with constant $\delta>0$ if for all $x\neq y$ there is $n\ge0$ with $d(f^{n}(x),f^{n}(y))>\delta$. A homeomorphism $f$ is expansive if the same holds with $n\in\Z$.
\end{definition}

\begin{definition}\label{def:conjugacies}
For $f,g\in C(X,X)$ we set
\[
[f,g]=\{h\in\HX(X):h\circ f=g\circ h\},\qquad C(f)=[f,f],\qquad [f]=\{hfh^{-1}:h\in\HX(X)\}.
\]
The elements of $[f,g]$ are the conjugacies from $f$ to $g$. $C(f)$ is the centraliser of $f$ in $\HX(X)$ and its elements are the symmetries of $f$. The map $f$ is rigid if $C(f)=\{\id\}$. The set $[f]$ is the conjugacy class of $f$ with the topology inherited from $C(X,X)$. We write
\[
N(X)=\{|[f,g]|:f,g\in\CH(X)\},\qquad [n]_X=\{(f,g)\in\CH(X)\times\CH(X):|[f,g]|=n\},
\]
where $\infty$ stands for any infinite cardinal.
\end{definition}

\begin{definition}\label{def:interval}
$\I=[0,1]$. A continuous map $f\colon\I\to\I$ is piecewise monotone if there are points $0=a_0<a_1<\dots<a_n=1$ such that $f$ is strictly monotone on each lap $[a_{i-1},a_i]$ and changes its direction of monotonicity at every turning point $a_1,\dots,a_{n-1}$. A turning point is a local maximum or a local minimum of $f$. The map $f$ is unimodal if $n=2$ and full-branch if $f$ maps every lap onto $\I$. The orientation pattern of $f$ is the sequence of signs $+$ or $-$ according to whether $f$ increases or decreases on the successive laps. For $m\ge2$ we write
\[
T_m(x)=\operatorname{dist}(mx,2\Z)
\]
which is the full-branch piecewise linear map with $m$ laps of slopes $\pm m$ whose first lap is increasing. $T=T_2$ is the tent map $1-|2x-1|$ and $L(x)=4x(1-x)$ is the logistic map. We write $\rho(x)=1-x$. A homeomorphism of $\I$ is either increasing or decreasing and $\HX^{+}(\I)$ denotes the subgroup of increasing ones.
\end{definition}

\begin{definition}\label{def:circle}
$\Sone=\R/\Z$ with the projection $\pi\colon\R\to\Sone$ and the arc length metric. Every continuous map $f\colon\Sone\to\Sone$ has a lift $F\colon\R\to\R$ with $\pi\circ F=f\circ\pi$ and $F(x+1)=F(x)+d$ for an integer $d$ called the degree of $f$. Two lifts differ by an integer. Homeomorphisms have degree $1$ or $-1$ and are called orientation-preserving or orientation-reversing accordingly. We write $R_a(x)=x+a$ for the rotations and $\kappa(x)=-x$ for the reflection and $E_d$ for the map with lift $x\mapsto dx$ and $p(x)=kx$ for the $k$-fold covering of $\Sone$ by itself. A circle map is piecewise monotone if a lift is piecewise monotone on $[0,1]$ with finitely many turning points. The turning points then alternate between local maxima and local minima of the lift and there are $m$ of each kind. A covering map of degree $d$ with $|d|\ge2$ is a circle map whose lift is strictly monotone. $\HX^{+}(\Sone)$ denotes the orientation-preserving homeomorphisms and $C^{+}(f)=C(f)\cap\HX^{+}(\Sone)$ which has index at most $2$ in $C(f)$ because the product of two orientation-reversing homeomorphisms preserves orientation.
\end{definition}

The following results from the literature are used in the paper.

\begin{proposition}[\cite{Ke,KS}]\label{fact:baire}
In a complete metric space a countable intersection of dense open sets is dense. For a transitive map of a compact metric space the set of transitive points is a dense $G_\delta$ set.
\end{proposition}

\begin{proposition}[\cite{CK}]\label{fact:kerekjarto}
An orientation-preserving homeomorphism of $\Sone$ of finite order is conjugate to a rotation by an orientation-preserving homeomorphism. A finite group of orientation-preserving homeomorphisms of $\Sone$ is cyclic and is conjugate by an orientation-preserving homeomorphism to a group of rotations. An orientation-reversing homeomorphism of $\Sone$ of finite order is an involution with exactly two fixed points.
\end{proposition}

\begin{proposition}[\cite{KH}]\label{fact:rotation}
Two orientation-preserving homeomorphisms of $\Sone$ that are conjugate by an orientation-preserving homeomorphism have the same rotation number and the rotation $R_a$ has rotation number $a$ modulo $1$. A circle homeomorphism with a periodic point has rational rotation number and every orbit converges to a periodic orbit and a circle homeomorphism with irrational rotation number has no periodic point.
\end{proposition}

\begin{proposition}[\cite{S,KH}]\label{fact:shub}
Let $f$ be a covering map of $\Sone$ of degree $d$ with $|d|\ge2$. There is a continuous surjection $H\colon\Sone\to\Sone$ of degree $1$ with nondecreasing lift such that $H\circ f=E_d\circ H$.
\end{proposition}

\begin{proposition}[\cite{Pa,MSz}]\label{fact:parry}
A transitive piecewise monotone interval map $f$ has positive topological entropy $h(f)$ and is conjugate by an increasing homeomorphism to a piecewise linear map of constant slope $e^{h(f)}$. A piecewise linear map of constant slope $s>1$ has entropy $\log s$ and the entropy of a piecewise monotone map $f$ equals $\lim_k\frac1k\log c_k$ where $c_k$ is the number of laps of $f^{k}$.
\end{proposition}

\begin{proposition}[\cite{Mi}]\label{fact:entropy}
Topological entropy is continuous on the set of continuous interval maps with at most $N$ laps for every $N$ and lower semicontinuous on $C(\I,\I)$.
\end{proposition}

\begin{proposition}[\cite{Ef,Ga}]\label{fact:effros}
Let a Polish group act continuously on a Polish space. The orbit map $g\mapsto g\cdot x$ is open onto the orbit of $x$ if and only if the orbit is a $G_\delta$ set.
\end{proposition}

\begin{proposition}[\cite{Ke}]\label{fact:dst}
A continuous image of a Polish space is analytic and analytic sets have the Baire property. A $G_\delta$ subset of a Polish space is Polish and a Polish subspace of a Polish space is a $G_\delta$. A set with the Baire property in the product of two Polish spaces is meagre if and only if the set of first coordinates whose section is meagre is comeagre.
\end{proposition}

\begin{proposition}[\cite{H}]\label{fact:hedlund}
The one-sided full $2$-shift has exactly two automorphisms.
\end{proposition}

\begin{proposition}[\cite{FM}]\label{fact:hurwitz}
A finite group of homeomorphisms of a closed orientable surface of genus $g\ge2$ is conjugate to a group of isometries of a hyperbolic metric and has order at most $84(g-1)$.
\end{proposition}

\begin{proposition}[\cite{BP}]\label{fact:kadec}
Every separable infinite-dimensional Banach space is homeomorphic to the Hilbert space $\ell^{2}$.
\end{proposition}

\begin{proposition}[\cite{BC,Ru,BM}]\label{fact:core}
For $\sqrt2<s\le2$ the restriction of the tent map of slope $s$ to its core interval is transitive. A transitive interval map is Devaney chaotic.
\end{proposition}

\begin{proposition}[\cite{Fr70}]\label{fact:franks}
Let $A$ be a hyperbolic automorphism of the torus $\T^{2}$ and let $u$ be a homeomorphism of $\T^{2}$ with $uA=Au$. Let $B$ be the linear map induced by $u$ on the fundamental group. Then $B$ commutes with $A$ and $u$ is the composite of $B$ with a translation by a fixed point of $A$.
\end{proposition}

\section{The coset structure and finite subgroups}\label{sec:coset}

\begin{proposition}\label{prop:finite-subgroup}
Let $X$ be a metric space and $f,g\colon X\to X$ continuous. If $h_0\in[f,g]$ then $[f,g]=h_0C(f)$ and $C(g)=h_0C(f)h_0^{-1}$. Hence $[f,g]$ is empty or a left coset of the subgroup $C(f)$ of $\HX(X)$ and $|[f,g]|\in\{0,|C(f)|\}$.
\end{proposition}

\begin{proof}
$C(f)$ is a subgroup. It contains $\id$ and if $hf=fh$ and $kf=fk$ then $hkf=hfk=fhk$ and $fh^{-1}=h^{-1}f$. Let $c\in C(f)$. Then $h_0cf=h_0fc=gh_0c$ so $h_0c\in[f,g]$. Conversely let $h\in[f,g]$. Then $h_0^{-1}hf=h_0^{-1}gh=fh_0^{-1}h$ so $h_0^{-1}h\in C(f)$ and $h\in h_0C(f)$. For $c\in C(f)$ we have $(h_0ch_0^{-1})g=h_0cfh_0^{-1}=h_0fch_0^{-1}=g(h_0ch_0^{-1})$. So $h_0C(f)h_0^{-1}\subseteq C(g)$ and the same argument applied to $h_0^{-1}\in[g,f]$ gives equality. A coset has the cardinality of the subgroup.
\end{proof}

\begin{corollary}\label{cor:finite-subgroup}
If $0<|[f,g]|=n<\infty$ then $C(f)$ is a finite subgroup of $\HX(X)$ of order $n$. The set $N(X)\setminus\{0\}$ is contained in the set of orders of finite subgroups of $\HX(X)$ together with the infinite cardinals. The conjugacy is unique if and only if $f$ and $g$ are conjugate and $f$ is rigid.
\end{corollary}

\begin{proof}
Immediate from Proposition~\ref{prop:finite-subgroup}.
\end{proof}

\begin{lemma}\label{lem:free}
Let $X$ be a compact metric space and $f\in\CH(X)$. If $h\in C(f)$ fixes a transitive point of $f$ then $h=\id$. Hence $C(f)$ acts freely on the dense $G_\delta$ set of transitive points and every nontrivial element of $C(f)$ has a nowhere dense set of fixed points.
\end{lemma}

\begin{proof}
Let $x$ be a transitive point and $h\in C(f)$ with $h(x)=x$. We show by induction that $h$ fixes every point of the orbit of $x$. The case $n=0$ is the assumption. If $h(f^{n}(x))=f^{n}(x)$ then $h(f^{n+1}(x))=h(f(f^{n}(x)))=f(h(f^{n}(x)))=f(f^{n}(x))=f^{n+1}(x)$ where the second equality is $hf=fh$. So the set $\{y:h(y)=y\}$ contains the orbit of $x$. This set is closed because $h$ is continuous and it contains the dense orbit of $x$ so it is all of $X$ and $h=\id$. Now let $h,k\in C(f)$ with $h(x)=k(x)$ for a transitive point $x$. Then $k^{-1}h\in C(f)$ fixes $x$ so $k^{-1}h=\id$ and $h=k$. This is the freeness of the action on transitive points. The transitive points form a dense $G_\delta$ set by Proposition~\ref{fact:baire}. If $h\in C(f)$ is not the identity then its fixed point set $\{y:h(y)=y\}$ is closed and contains no transitive point by the first part. A closed set that misses a dense set has empty interior and so it is nowhere dense.
\end{proof}

\begin{lemma}\label{lem:expansive-countable}
Let $X$ be a compact metric space and let $f\in\CH(X)$ be positively expansive or an expansive homeomorphism with constant $\delta$. If $h,k\in C(f)$ and $D(h,k)<\delta$ then $h=k$. Hence $C(f)$ is countable.
\end{lemma}

\begin{proof}
Suppose $h\neq k$ and choose $x$ with $h(x)\neq k(x)$. Since $f$ is expansive with constant $\delta$ there is an integer $n$ with $d(f^{n}(h(x)),f^{n}(k(x)))>\delta$ where $n\ge0$ when $f$ is positively expansive and $n\in\Z$ when $f$ is an expansive homeomorphism. The symmetries $h$ and $k$ commute with $f$ and hence with every power $f^{n}$ with $n\ge0$ and when $f$ is a homeomorphism also with $f^{-1}$ because $hf=fh$ gives $f^{-1}h=hf^{-1}$ after multiplying by $f^{-1}$ on both sides. So $f^{n}(h(x))=h(f^{n}(x))$ and $f^{n}(k(x))=k(f^{n}(x))$ and we obtain $d(h(y),k(y))>\delta$ for the point $y=f^{n}(x)$. This contradicts $D(h,k)<\delta$. Hence any two distinct elements of $C(f)$ are at uniform distance at least $\delta$. The balls of radius $\delta/2$ around the elements of $C(f)$ are pairwise disjoint open subsets of $\HX(X)$. A separable metric space contains a countable dense set which meets every nonempty open set so a family of pairwise disjoint nonempty open sets is countable. Hence $C(f)$ is countable.
\end{proof}

\begin{remark}
Walters \cite{Wa70} proved that an expansive homeomorphism has a discrete centraliser. Lemma~\ref{lem:expansive-countable} gives the separation constant, the countability and covers positively expansive maps which are not invertible. We include the short proof because the constant $\delta$ is used again in Section~\ref{sec:topology}.
\end{remark}

\begin{lemma}\label{lem:homeo-infinite}
Let $X$ be a compact metric space and $f\in\CH(X)$ a homeomorphism. Then $f^{n}\neq\id$ for all $n\ge1$ and $C(f)$ contains the infinite cyclic group generated by $f$. Hence $|[f,g]|\in\{0,\infty\}$ for every $g$.
\end{lemma}

\begin{proof}
Suppose $f^{n}=\id$ for some $n\ge1$. Then $f^{n}(x)=x$ for every $x$ so the orbit of every point has at most $n$ points. A finite set is closed and it is not dense in $X$ because $X$ has infinitely many points. So no point is transitive which contradicts the transitivity of $f$ by Proposition~\ref{fact:baire}. Hence $f^{n}\neq\id$ for all $n\ge1$ and also $f^{n}\neq f^{m}$ for $n\neq m$ since $f^{n}=f^{m}$ with $n>m$ gives $f^{n-m}=\id$ after composing with $f^{-m}$. The powers $f^{n}$ with $n\in\Z$ are homeomorphisms that commute with $f$ so they form an infinite cyclic subgroup of $C(f)$. By Proposition~\ref{prop:finite-subgroup} $|[f,g]|$ is $0$ or $|C(f)|$ and the latter is infinite.
\end{proof}

\begin{lemma}\label{lem:finite-order}
Let $J$ be a nondegenerate interval of $\R$. An increasing homeomorphism of $J$ of finite order is the identity. A finite subgroup of $\HX(J)$ has order $1$ or $2$ and a nontrivial element of it is a decreasing involution.
\end{lemma}

\begin{proof}
A homeomorphism $h$ of an interval $J$ is a continuous injective map of a connected subset of $\R$ onto $J$ and such a map is strictly monotone by the intermediate value theorem. The composite of two decreasing homeomorphisms is increasing and the inverse of an increasing one is increasing so the increasing homeomorphisms form a subgroup of index at most $2$. Let $h$ be increasing and not the identity and choose $x$ with $h(x)\neq x$. Suppose $h(x)>x$. Applying the increasing map $h$ to the inequality $h(x)>x$ gives $h^{2}(x)>h(x)$ and by induction $h^{k+1}(x)>h^{k}(x)$ for all $k$. So $x<h(x)<h^{2}(x)<\cdots$ is a strictly increasing sequence and $h^{k}(x)>x$ for all $k\ge1$. Hence $h^{k}\neq\id$ for every $k\ge1$ and $h$ has infinite order. The case $h(x)<x$ gives a strictly decreasing sequence and the same conclusion. Now let $G$ be a finite subgroup of $\HX(J)$. Every element of $G$ has finite order so the increasing elements of $G$ are the identity only. Since the increasing elements form a subgroup of index at most $2$ in $G$ the group $G$ has at most $2$ elements and a nontrivial element is decreasing and of order $2$.
\end{proof}

The following two results describe how symmetries behave under quotients by finite groups of symmetries and under products. They are the general principles behind the constructions of Sections~\ref{sec:interval} and~\ref{sec:circle}.

\begin{theorem}\label{thm:descent}
Let $X$ be a compact metric space and $f\in\CH(X)$. Let $G\le C(f)$ be a finite subgroup acting freely on $X$ and let $q\colon X\to Y=X/G$ be the quotient map onto the orbit space with the quotient topology. Then $Y$ is a compact metric space and there is a unique continuous map $\bar f\colon Y\to Y$ with $q\circ f=\bar f\circ q$ and $\bar f\in\CH(Y)$. Every $h$ in the normaliser $N=\{h\in C(f):hGh^{-1}=G\}$ induces a symmetry $\bar h\in C(\bar f)$ with $q\circ h=\bar h\circ q$ and the map $h\mapsto\bar h$ is a homomorphism $N\to C(\bar f)$ with kernel $G$. In particular if $\bar f$ is rigid then $N=G$ and if $C(f)$ is abelian or $G$ is the unique subgroup of its order in $C(f)$ then $C(f)/G$ embeds into $C(\bar f)$.
\end{theorem}

\begin{proof}
A finite group acting freely by homeomorphisms on a compact metric space acts properly discontinuously and the orbit space is a compact Hausdorff space which is metrisable by the metric $\bar d(Gx,Gy)=\min\{d(cx,c'y):c,c'\in G\}$. Since every $c\in G$ commutes with $f$ the map $f$ sends orbits to orbits and induces $\bar f$ with $q\circ f=\bar f\circ q$. It is continuous because $q$ is a quotient map and $\bar f\circ q=q\circ f$ is continuous and it is unique because $q$ is surjective. The map $\bar f$ is transitive because the image of a transitive point of $f$ under the surjection $q$ is a transitive point of $\bar f$ and its periodic points are dense because the image of a periodic point of $f$ is periodic for $\bar f$ and $q$ is a continuous surjection so images of dense sets are dense. Let $h\in N$. Then $h$ maps the orbit $Gx$ onto $hGx=hGh^{-1}hx=G(hx)$ so $h$ permutes the orbits and induces a bijection $\bar h$ of $Y$ with $q\circ h=\bar h\circ q$. It is continuous since $q$ is a quotient map and its inverse is the map induced by $h^{-1}\in N$. From $q\circ h\circ f=\bar h\circ q\circ f=\bar h\circ\bar f\circ q$ and $q\circ f\circ h=\bar f\circ q\circ h=\bar f\circ\bar h\circ q$ and $hf=fh$ and surjectivity of $q$ we get $\bar h\bar f=\bar f\bar h$. The map $h\mapsto\bar h$ is a homomorphism because $q\circ hk=\bar h\circ q\circ k=\bar h\bar k\circ q$. Its kernel consists of the $h$ with $q\circ h=q$ which are the maps that send every point into its own orbit. Let $h$ be such a map and let $x$ be a transitive point of $f$. Then $h(x)=c(x)$ for some $c\in G$ and for every $n$ we get $h(f^{n}(x))=f^{n}(h(x))=f^{n}(c(x))=c(f^{n}(x))$ because $c$ commutes with $f$. So $h$ and $c$ agree on the dense orbit of $x$ and $h=c\in G$ by continuity. Conversely $G$ lies in the kernel. If $\bar f$ is rigid then $N$ equals the kernel $G$. If $C(f)$ is abelian then $N=C(f)$ and if $G$ is the unique subgroup of its order then every $h\in C(f)$ satisfies $hGh^{-1}=G$ so again $N=C(f)$ and $C(f)/G$ embeds into $C(\bar f)$.
\end{proof}

\begin{proposition}\label{prop:products-general}
Let $X$ and $Y$ be compact metric spaces and $f\in\CH(X)$ and $g\in\CH(Y)$ with $f\times g\in\CH(X\times Y)$. Then $(c,c')\mapsto c\times c'$ embeds $C(f)\times C(g)$ as a closed subgroup of $C(f\times g)$ and $[f,f']\times[g,g']\subseteq[f\times g,f'\times g']$ for all $f'\in[f]$ and $g'\in[g]$. If $X=Y$ and $f=g$ then the coordinate exchange $\tau(x,y)=(y,x)$ lies in $C(f\times f)$ and normalises $C(f)\times C(f)$ and $f\times f$ is never rigid. If $f$ and $g$ are topologically mixing then $f\times g\in\CH(X\times Y)$.
\end{proposition}

\begin{proof}
If $cf=fc$ and $c'g=gc'$ then $(c\times c')(f\times g)=cf\times c'g=fc\times gc'=(f\times g)(c\times c')$ and likewise for conjugacies. The map $(c,c')\mapsto c\times c'$ is an injective continuous homomorphism of $\HX(X)\times\HX(Y)$ into $\HX(X\times Y)$ for the maximum metric on $X\times Y$ since $D(c\times c',e\times e')=\max(D(c,e),D(c',e'))$. Its image is closed because a uniform limit of product maps $c_k\times c'_k$ is a product map: the coordinates $c_k$ and $c'_k$ converge uniformly to continuous maps $c$ and $c'$ and the limit is $c\times c'$. So $C(f)\times C(g)$ is closed in $C(f\times g)$. For $f=g$ we have $\tau(f\times f)(x,y)=(f(y),f(x))=(f\times f)\tau(x,y)$ and $\tau(c\times c')\tau=c'\times c$ and $\tau$ is not a product map so $C(f\times f)\neq\{\id\}$. If $f$ and $g$ are mixing then for nonempty open $U\times U'$ and $V\times V'$ there is $N$ with $f^{n}(U)\cap V\neq\emptyset$ and $g^{n}(U')\cap V'\neq\emptyset$ for all $n\ge N$ so $f\times g$ is transitive and its periodic points are the pairs of periodic points which are dense.
\end{proof}

\section{Symmetries of piecewise monotone maps}\label{sec:symmetries}

In this section symmetries of piecewise monotone chaotic maps of the interval and of the circle are discussed. Throughout $f$ is piecewise monotone and chaotic on $\I$ or on $\Sone$ and $\Crit(f)$ is its finite set of turning points. We write $B(f)=\bigcup_{k\ge0}f^{-k}(\Crit(f))$ for the set of all preimages of turning points. A lap of $f^{k}$ is a maximal closed interval or arc on which $f^{k}$ is monotone.

\begin{lemma}\label{lem:fibres}
Let $f$ be a piecewise monotone map of $\I$ or $\Sone$. Then every fibre $f^{-1}(x)$ is finite with at most one point in each lap. Every iterate $f^{k}$ is piecewise monotone and the set of end points of the laps of all iterates together with the end points of $\I$ is the set $B(f)$.
\end{lemma}

\begin{proof}
$f$ is injective on each lap and there are finitely many laps so a fibre has at most one point per lap. The turning points of $f^{k+1}=f\circ f^{k}$ are the turning points of $f^{k}$ together with the points $y$ at which $f^{k}$ is locally injective and $f^{k}(y)$ is a turning point of $f$. So the turning points of $f^{k+1}$ lie in $\bigcup_{j\le k}f^{-j}(\Crit(f))$ and conversely every point of $f^{-k}(\Crit(f))$ is a turning point of some $f^{j}$ with $j\le k+1$. By induction every $f^{k}$ is piecewise monotone with turning points in $B(f)$ and $B(f)$ is the union of all these turning point sets.
\end{proof}

\begin{lemma}\label{lem:sym-fibres}
Let $f$ be a piecewise monotone map of $\I$ or $\Sone$ and $h\in C(f)$. Then $h$ maps $\Crit(f)$ onto itself and maps $f^{-1}(x)$ onto $f^{-1}(h(x))$ for every $x$ and maps $B(f)$ onto itself.
\end{lemma}

\begin{proof}
A turning point of $f$ is a point at which $f$ is not locally injective. From $f=h^{-1}fh$ and the fact that $h$ is a homeomorphism $f$ is locally injective at $c$ if and only if it is locally injective at $h(c)$. So $h(\Crit(f))=\Crit(f)$. If $f(y)=x$ then $f(h(y))=h(f(y))=h(x)$ so $h(f^{-1}(x))\subseteq f^{-1}(h(x))$ and the reverse inclusion follows by applying this to $h^{-1}$. By induction $h$ maps $f^{-k}(\Crit(f))$ onto itself for every $k$ and hence $B(f)$ onto itself.
\end{proof}

\begin{lemma}\label{lem:sym-type}
Let $f$ be a piecewise monotone map of $\I$ and $h\in C(f)$. If $h$ is increasing then $h$ maps each local extremum of $f$ to a local extremum of the same kind. If $h$ is decreasing then $h$ maps each local extremum of $f$ to a local extremum of the opposite kind. On $\Sone$ the same holds for the local extrema of a lift with orientation-preserving symmetries in place of increasing ones and orientation-reversing symmetries in place of decreasing ones.
\end{lemma}

\begin{proof}
Let $c$ be a local maximum of $f$ and let $U$ be a neighbourhood of $c$ with $f(y)\le f(c)$ for all $y\in U$. Then $h(U)$ is a neighbourhood of $h(c)$ and every point of it has the form $h(y)$ with $y\in U$. For such a point $f(h(y))=h(f(y))$ and $f(h(c))=h(f(c))$. If $h$ is increasing then $f(y)\le f(c)$ gives $h(f(y))\le h(f(c))$ so $f\le f(h(c))$ on $h(U)$ and $h(c)$ is a local maximum. If $h$ is decreasing then $f(y)\le f(c)$ gives $h(f(y))\ge h(f(c))$ so $f\ge f(h(c))$ on $h(U)$ and $h(c)$ is a local minimum. The same argument with the inequalities reversed treats a local minimum $c$. On $\Sone$ let $H$ be a lift of $h$ and $F$ a lift of $f$. Then $H\circ F=F'\circ H$ for a lift $F'$ of $f$ and $F'$ differs from $F$ by an integer so $F'$ and $F$ have the same local extrema. The lift $H$ is increasing when $h$ preserves orientation and decreasing when $h$ reverses orientation and the argument above applies to $F$ and $H$ and $F'$ in place of $f$ and $h$ and $f$.
\end{proof}

\begin{lemma}\label{lem:order}
An increasing homeomorphism of $\I$ that maps a finite set onto itself fixes it pointwise. An orientation-preserving homeomorphism of $\Sone$ that maps a finite set onto itself and fixes one of its points fixes it pointwise.
\end{lemma}

\begin{proof}
Let $h$ be an increasing homeomorphism of $\I$ and $A=\{a_1<a_2<\dots<a_n\}$ a finite set with $h(A)=A$. Since $h$ is increasing $h(a_1)<h(a_2)<\dots<h(a_n)$ is an increasing enumeration of $A$ and the increasing enumeration of a finite totally ordered set is unique. So $h(a_i)=a_i$ for every $i$. On $\Sone$ let $h$ be orientation-preserving and $A=\{a_1,\dots,a_n\}$ listed in cyclic order with $h(A)=A$ and $h(a_1)=a_1$. An orientation-preserving homeomorphism has an increasing lift and so it maps the open arc from $a_i$ to $a_{i+1}$ in the positive direction onto the open arc from $h(a_i)$ to $h(a_{i+1})$ in the positive direction. Since $h(A)=A$ and the arc from $a_i$ to $a_{i+1}$ contains no point of $A$ its image contains no point of $A$ and so $h(a_{i+1})$ is the successor of $h(a_i)$ in the cyclic order of $A$. Starting from $h(a_1)=a_1$ we get $h(a_2)=a_2$ and by induction $h(a_i)=a_i$ for all $i$.
\end{proof}

\begin{lemma}\label{lem:homterval}
Let $f$ be a transitive piecewise monotone map of $\I$ or $\Sone$. There is no nonempty open interval or arc $J$ such that $f^{n}$ is injective on $J$ for every $n\ge0$. Consequently $B(f)$ is dense.
\end{lemma}

\begin{proof}
Suppose $J$ is a nonempty open interval or arc on which all $f^{n}$ are injective. Enlarge $J$ to a maximal such set which is again an open interval or arc because a union of a chain of such sets is one. We claim that $f^{n}(J)\cap J\neq\emptyset$ implies $f^{n}(J)\subseteq J$ for $n\ge1$. Indeed $f^{n}(J)$ is an open interval or arc since $f^{n}$ is injective on $J$. If it meets $J$ but is not contained in $J$ then $A=J\cup f^{n}(J)$ is a strictly larger open interval or arc. Every $f^{m}$ is locally injective at every point of $A$ because such a point is interior to $J$ or to $f^{n}(J)$ and $f^{m}$ is injective on $J$ and $f^{m}$ is injective on $f^{n}(J)$ since $f^{m+n}$ is injective on $J$. A continuous map of an interval or arc that is locally injective is injective. So all $f^{m}$ are injective on $A$ which contradicts maximality. By transitivity there is $n\ge1$ with $f^{n}(J)\cap J\neq\emptyset$ and so $f^{n}(J)\subseteq J$. Put $g=f^{n}$. Then $g$ maps $J$ injectively and monotonically into itself. The $g$-orbit of any point of $J$ is a monotone sequence or alternates between two monotone sequences and so it converges to at most two points. Now let $x\in J$ be a transitive point of $f$ which exists by Proposition~\ref{fact:baire}. The set of times $k$ with $f^{k}(x)\in J$ is a union of residue classes modulo $n$ from some time on because $f^{k}(x)\in J$ implies $f^{k+n}(x)=g(f^{k}(x))\in J$. For each residue class $r$ the points $f^{r+in}(x)=g^{i}(f^{r}(x))$ form a $g$-orbit in $J$ which has at most two limit points. So the orbit of $x$ meets $J$ in a set with finitely many limit points and it is not dense in $J$. This contradicts transitivity of $x$. Finally if $B(f)$ were not dense there would be a nonempty open $J$ disjoint from $B(f)$. Then no $f^{k}(J)$ contains a turning point so $f^{k}(J)$ lies in a lap of $f$ and by induction every $f^{k}$ is injective on $J$ which we have just excluded.
\end{proof}

\begin{theorem}\label{thm:interval-sym}
Let $f\in\CH(\I)$ be piecewise monotone. Then every increasing symmetry of $f$ is the identity and $|C(f)|\le2$.
\end{theorem}

\begin{proof}
Let $h\in C(f)$ be increasing and let $R$ be the set of fixed points of $h$ which is closed. By Lemma~\ref{lem:sym-fibres} $h$ maps the finite set $\Crit(f)$ onto itself and by Lemma~\ref{lem:order} it fixes it pointwise. So $\Crit(f)\subseteq R$. Let $x\in R$. By Lemmas~\ref{lem:fibres} and~\ref{lem:sym-fibres} $h$ maps the finite set $f^{-1}(x)$ onto $f^{-1}(h(x))=f^{-1}(x)$ and by Lemma~\ref{lem:order} it fixes it pointwise. So $f^{-1}(R)\subseteq R$ and by induction $B(f)\subseteq R$. By Lemma~\ref{lem:homterval} $B(f)$ is dense and so $R=\I$ and $h=\id$. The increasing symmetries form a subgroup of index at most $2$ in $C(f)$ and so $|C(f)|\le2$.
\end{proof}

\begin{remark}
The first assertion of Theorem~\ref{thm:interval-sym} is equivalent to the uniqueness theorem of Shultz \cite{Sh07} for Parry maps which says that an increasing conjugacy between two transitive maps of constant slope is the identity. This extends the result of Block and Coven \cite{BCov87} for Markov maps. Our proof does not pass through constant slope models and uses only Lemma~\ref{lem:homterval}. The bound $|C(f)|\le2$ and the structure of the decreasing symmetry in Lemma~\ref{lem:reversing-interval} and the parity criterion of Proposition~\ref{prop:parity} are the statements used in the rest of the paper.
\end{remark}

\begin{lemma}\label{lem:reversing-interval}
Let $f\in\CH(\I)$ be piecewise monotone and let $r\in C(f)$ be decreasing. Then $r$ is an involution with exactly one fixed point $c$ and $f(c)=c$ and the number of laps of $f$ is odd and $r$ maps the $i$-th lap onto the $(n+1-i)$-th lap.
\end{lemma}

\begin{proof}
$r^{2}$ is an increasing symmetry so $r^{2}=\id$ by Theorem~\ref{thm:interval-sym}. A decreasing homeomorphism of $\I$ has exactly one fixed point $c$ by the intermediate value theorem applied to $r(x)-x$. Since $f(c)=f(r(c))=r(f(c))$ the point $f(c)$ is fixed by $r$ and so $f(c)=c$. By Lemma~\ref{lem:sym-fibres} $r$ maps turning points to turning points and being decreasing it reverses their order. So it maps the $i$-th lap onto the $(n+1-i)$-th lap. If $n$ were even then $r$ would map the turning point $a_{n/2}$ to itself so $c=a_{n/2}$ would be a turning point. But by Lemma~\ref{lem:sym-type} a decreasing symmetry maps local maxima to local minima and $c$ cannot be both. So $n$ is odd.
\end{proof}

\begin{proposition}\label{prop:parity}
Let $f\in\CH(\I)$ be piecewise monotone with $n$ laps. If $n$ is even then $f$ is rigid. In particular every chaotic unimodal map is rigid and the tent map is rigid. For odd $m$ the map $T_m$ satisfies $T_m\rho=\rho T_m$ and $|C(T_m)|=2$ and for even $m$ the map $T_m$ is rigid.
\end{proposition}

\begin{proof}
By Theorem~\ref{thm:interval-sym} a nontrivial symmetry is decreasing and by Lemma~\ref{lem:reversing-interval} it forces an odd number of laps. So maps with an even number of laps are rigid. Unimodal maps have two laps. The tent map and the maps $T_m$ are in $\CH(\I)$ by Lemma~\ref{lem:fb-leo} below. For odd $m$ we have $T_m(1-x)=\operatorname{dist}(m-mx,2\Z)=\operatorname{dist}(mx-m,2\Z)=\operatorname{dist}(mx+1,2\Z)=1-\operatorname{dist}(mx,2\Z)$ because $m$ is odd and $\operatorname{dist}(t+1,2\Z)=1-\operatorname{dist}(t,2\Z)$. So $\rho\in C(T_m)$ and $|C(T_m)|=2$ by Theorem~\ref{thm:interval-sym}.
\end{proof}

\begin{lemma}\label{lem:fb-leo}
Let $u$ be a full-branch piecewise monotone map of $\I$ which is piecewise expanding in the sense that $|u(x)-u(y)|\ge\lambda|x-y|$ for $x,y$ in one lap with $\lambda>1$. Then $u$ is locally eventually onto and $u\in\CH(\I)$. The composite of two such maps is again such a map with lap number the product of the lap numbers. In particular $T_m\in\CH(\I)$ and $T_m^{k}$ is full-branch with $m^{k}$ laps.
\end{lemma}

\begin{proof}
If $u$ and $u'$ are full-branch piecewise expanding then the laps of $u'\circ u$ are the sets $P\cap u^{-1}(P')$ with $P$ a lap of $u$ and $P'$ a lap of $u'$. Each is an interval mapped by $u$ homeomorphically onto $P'$ and then by $u'$ onto $\I$ with expansion at least $\lambda\lambda'$. So $u'\circ u$ is full-branch piecewise expanding with the product of the lap numbers. By induction $u^{k}$ is full-branch piecewise expanding with expansion $\lambda^{k}$. Every lap of $u^{k}$ is mapped onto $\I$ so it has length at most $\lambda^{-k}$. A nonempty open interval $U$ therefore contains a lap of $u^{k}$ for large $k$ and then $u^{k}(U)=\I$. So $u$ is locally eventually onto and transitive. Since $u^{k}(U)=\I\supseteq U$ the continuous map $u^{k}$ has a fixed point in $U$ by the intermediate value theorem and periodic points are dense.
\end{proof}

We now turn to the circle.

\begin{lemma}\label{lem:kernel-circle}
Let $f\in\CH(\Sone)$ be piecewise monotone with $m\ge1$ local maxima and let $h\in C^{+}(f)$ fix one local maximum of $f$. Then $h=\id$.
\end{lemma}

\begin{proof}
By Lemmas~\ref{lem:sym-fibres} and~\ref{lem:sym-type} $h$ maps the set $M$ of local maxima onto itself preserving the cyclic order and fixing one point so by Lemma~\ref{lem:order} it fixes $M$ pointwise. Between two consecutive local maxima there is exactly one local minimum and $h$ maps the set of local minima onto itself preserving cyclic order and the arcs between consecutive maxima so it fixes every local minimum. Thus $h$ fixes $\Crit(f)$ pointwise and maps every lap $P$ of $f$ onto itself. Let $R$ be the closed set of fixed points of $h$. Let $x\in R$ and $y\in f^{-1}(x)$ and let $P$ be the lap containing $y$. Then $f(h(y))=h(f(y))=h(x)=x=f(y)$ and $h(y)\in P$ and $f$ is injective on $P$. So $h(y)=y$. Hence $f^{-1}(R)\subseteq R$ and by induction $B(f)\subseteq R$ which is dense by Lemma~\ref{lem:homterval}. So $R=\Sone$.
\end{proof}

\begin{proposition}\label{prop:gcd}
Let $f\in\CH(\Sone)$ be piecewise monotone of degree $d$ with $m\ge1$ local maxima. Then $C^{+}(f)$ is a cyclic group of order $k$ dividing $\gcd(m,d-1)$ where $\gcd(m,0)=m$ and $C^{+}(f)$ is conjugate by an orientation-preserving homeomorphism to the group of rotations $\langle R_{1/k}\rangle$. Every nontrivial element of $C^{+}(f)$ has no fixed point.
\end{proposition}

\begin{proof}
By Lemmas~\ref{lem:sym-fibres} and~\ref{lem:sym-type} $C^{+}(f)$ acts on the set $M$ of $m$ local maxima by cyclic-order-preserving bijections and by Lemma~\ref{lem:kernel-circle} the action is free. A cyclic-order-preserving bijection of $M$ is a cyclic shift and the group of cyclic shifts of $M$ is cyclic of order $m$. So $C^{+}(f)$ embeds into $\Z_m$ and is cyclic of order $k$ dividing $m$. By Proposition~\ref{fact:kerekjarto} there is $u\in\HX^{+}(\Sone)$ with $u^{-1}C^{+}(f)u=\langle R_{1/k}\rangle$. Let $f'=u^{-1}fu$ which commutes with $R_{1/k}$ and has degree $d$. Let $F'$ be a lift of $f'$. The relation $f'R_{1/k}=R_{1/k}f'$ gives $F'(x+1/k)=F'(x)+1/k+i$ for an integer $i$ independent of $x$ by continuity. Applying this $k$ times gives $F'(x+1)=F'(x)+1+ki$ while $F'(x+1)=F'(x)+d$. So $d-1=ki$ and $k$ divides $d-1$. A nontrivial rotation $R_{j/k}$ has no fixed point and neither has its conjugate.
\end{proof}

\begin{lemma}\label{lem:reversing-circle}
Let $f\in\CH(\Sone)$ be piecewise monotone with turning points and let $r\in C(f)$ reverse orientation. Then $r$ is an involution with exactly two fixed points and $rcr^{-1}=c^{-1}$ for every $c\in C^{+}(f)$ so that $C(f)=C^{+}(f)\rtimes\langle r\rangle$ is dihedral of order $2|C^{+}(f)|$.
\end{lemma}

\begin{proof}
$r^{2}\in C^{+}(f)$ which is finite by Proposition~\ref{prop:gcd} so $r$ has finite order and by Proposition~\ref{fact:kerekjarto} it is an involution with two fixed points. Let $k=|C^{+}(f)|$ and $u$ as in Proposition~\ref{prop:gcd} and $c\in C^{+}(f)$ with $u^{-1}cu=R_{j/k}$. Then $u^{-1}rcr^{-1}u=vR_{j/k}v^{-1}$ with $v=u^{-1}ru$ orientation-reversing and $\kappa R_{j/k}\kappa=R_{-j/k}$ gives $u^{-1}rcr^{-1}u=(v\kappa)R_{-j/k}(v\kappa)^{-1}$ with $v\kappa$ orientation-preserving. By Proposition~\ref{fact:rotation} the element $u^{-1}rcr^{-1}u$ of $\langle R_{1/k}\rangle$ has rotation number $-j/k$ and so it equals $R_{-j/k}$. Hence $rcr^{-1}=c^{-1}$. Since $C^{+}(f)$ has index $2$ in $C(f)$ and $r\notin C^{+}(f)$ the group $C(f)$ is generated by $C^{+}(f)$ and the involution $r$ with the dihedral relation.
\end{proof}

\begin{lemma}\label{lem:markov}
Let $f$ be a piecewise monotone circle map with a lift $F$ such that $F(0)=0$ and $F$ maps every turning point into $\Z$ and $|F(x)-F(y)|\ge\lambda|x-y|$ for $x,y$ in one lap with $\lambda>1$ and such that $|d|\ge2$ or $F([0,1])$ contains an interval $[c,c+2]$ with $c\in\Z$ where $d$ is the degree. Then $f$ is locally eventually onto and $f\in\CH(\Sone)$.
\end{lemma}

\begin{proof}
$F$ maps $\Z$ into $\Z$ because $F(0)=0$ and $F(x+1)=F(x)+d$. Let $P$ be a lap of $F^{k}$. Its end points are turning points of $F^{k}$ and each of them is mapped by some $F^{j}$ with $j<k$ to a turning point of $F$ and then by $F^{k-j}$ into $\Z$. So $F^{k}(P)$ is an interval with distinct integer end points and length at least $1$ while $|P|\le A\lambda^{-k}$ for a constant $A$ bounding the lengths of images of laps. Every arc $J$ lifted to an interval $\tilde J$ contains a lap $P$ of $F^{k}$ for large $k$ so $F^{k}(\tilde J)\supseteq[a,a+1]$ for an integer $a$ and $f^{k}(J)=\Sone$. We claim that $F^{m}([a,a+1])$ contains an interval with integer end points of length at least $m+1$ for every integer $a$ and $m\ge1$. If $|d|\ge2$ then $F([b,b+1])$ contains the interval between $F(b)=bd$ and $F(b+1)=(b+1)d$ of length $|d|\ge2$ for every integer $b$ and if $F^{m}([a,a+1])\supseteq[b,b+L]$ with $L\ge m+1$ then $F^{m+1}([a,a+1])\supseteq\bigcup_{i<L}F([b+i,b+i+1])$ which contains the interval between $bd$ and $(b+L)d$ of length $L|d|\ge L+1$. If $|d|\le1$ then $F(y+j)=F(y)+jd$ and $F([b,b+1])=F([0,1])+bd\supseteq[c+bd,c+bd+2]$ and if $F^{m}([a,a+1])\supseteq[b,b+L]$ then $F^{m+1}([a,a+1])\supseteq\bigcup_{i<L}[c+(b+i)d,c+(b+i)d+2]$ which is an interval of length at least $L+1$ since consecutive members overlap or abut for $|d|\le1$. This proves the claim. Now let $P=[p,q]\subseteq\tilde J$ be the lap of $F^{k}$ found above with $F^{k}(P)\supseteq[a,a+1]$. For $m\ge2$ the set $F^{k+m}(P)$ contains an interval of length at least $3$ and hence contains $P+c'$ for some integer $c'$. The continuous function $x\mapsto F^{k+m}(x)-x-c'$ on $P$ is $\le0$ at a point where $F^{k+m}$ takes the value $p+c'$ and $\ge0$ at a point where it takes the value $q+c'$. By the intermediate value theorem it vanishes at some $x\in P$ and $x$ projects to a periodic point of $f$ in $J$.
\end{proof}

\begin{proposition}\label{prop:coverings}
Let $f\in\CH(\Sone)$ be a covering map of degree $d$. Then $|d|\ge2$ and $f$ is conjugate to $E_d$ and $C(E_d)$ consists of the maps $z\mapsto\omega z$ and $z\mapsto\omega\bar z$ with $\omega^{d-1}=1$. So $C(f)$ is dihedral of order $2|d-1|$.
\end{proposition}

\begin{proof}
A covering of degree $0$ or $\pm1$ is constant or a homeomorphism up to the identification and neither is chaotic by Lemma~\ref{lem:homeo-infinite} and the fact that constant maps are not transitive; precisely a covering map has $|d|\ge1$ and for $|d|=1$ it is a homeomorphism which is excluded because a chaotic circle homeomorphism does not exist: its rotation number would be irrational by transitivity and then there are no periodic points. So $|d|\ge2$. By Proposition~\ref{fact:shub} there is a degree-one surjection $H$ with nondecreasing lift and $Hf=E_dH$. The fibres of $H$ are points or closed arcs and $f$ maps fibres into fibres since $H(f(x))=E_d(H(x))$. Suppose some fibre $J$ is a nondegenerate arc. Its interior contains a periodic point $x$ of $f$ of some period $q$. Then $f^{q}(J)$ lies in the fibre containing $f^{q}(x)=x$ which is $J$. The set $K=J\cup f(J)\cup\dots\cup f^{q-1}(J)$ is closed and $f(K)\subseteq K$ and it has nonempty interior. It is a union of $q$ fibres of $H$ and so $H(K)$ is finite. Since $H$ is surjective $K\neq\Sone$. A transitive point enters the interior of $K$ and then stays in $K$ so its orbit is not dense. This contradiction shows that $H$ is injective and hence a homeomorphism conjugating $f$ to $E_d$. For the centraliser let $h\in C(E_d)$. The fixed points of $E_d$ are the $(d-1)$-th roots of unity and $h$ permutes them. Composing with a rotation by a $(d-1)$-th root of unity which commutes with $E_d$ we may assume $h(1)=1$ and composing with $\kappa$ we may assume that $h$ preserves orientation. Then $h$ maps the set $E_d^{-k}(1)$ of $|d|^{k}$-th roots of unity onto itself preserving cyclic order and fixing $1$ so it fixes it pointwise by Lemma~\ref{lem:order}. These sets are dense so $h=\id$.
\end{proof}

\section{Topological properties of the sets of conjugacies}\label{sec:topology}

In this section $X$ is a compact metric space and $f,g\in\CH(X)$ are conjugate. We regard $[f,g]$ as a subspace of the Polish group $\HX(X)$ and determine its topological properties. The guiding principle is Proposition~\ref{prop:finite-subgroup}. The set $[f,g]$ is a coset of $C(f)$ and so every topological property of $[f,g]$ is a property of the closed subgroup $C(f)$. We also answer the question whether every homeomorphism of $X$ is a conjugacy between chaotic maps and we describe the closure of $[f,g]$ in the larger space $C(X,X)$.

\begin{proposition}\label{prop:closed-homeo}
Let $h_0\in[f,g]$. The map $c\mapsto h_0\circ c$ is a homeomorphism of $C(f)$ onto $[f,g]$ and the map $c\mapsto c\circ h_0$ is a homeomorphism of $C(g)$ onto $[f,g]$. The sets $C(f)$ and $[f,g]$ are closed in $\HX(X)$ and they are Polish spaces. With the operation $h\ast k=h\circ h_0^{-1}\circ k$ the set $[f,g]$ is a topological group with neutral element $h_0$ isomorphic to $C(f)$.
\end{proposition}

\begin{proof}
By Proposition~\ref{prop:finite-subgroup} we have $[f,g]=h_0C(f)=C(g)h_0$. Left and right multiplication by a fixed element are homeomorphisms of the topological group $\HX(X)$ and they carry $C(f)$ and $C(g)$ onto $[f,g]$. The set $C(f)$ is closed. Indeed if $c_k\to c$ uniformly with $c_kf=fc_k$ then $cf=\lim c_kf=\lim fc_k=fc$ by the joint continuity of composition in Definition~\ref{def:spaces}. Hence $[f,g]$ is closed as the image of a closed set under a homeomorphism of $\HX(X)$. A closed subset of a Polish space is Polish. Finally $hh_0^{-1}\in C(g)$ for $h\in[f,g]$ and $C(g)h_0C(f)=h_0C(f)$ so $\ast$ is a well defined operation on $[f,g]$ and $h_0c\ast h_0c'=h_0cc'$ shows that $c\mapsto h_0c$ is an isomorphism of topological groups.
\end{proof}

\begin{remark}
The homeomorphism $c\mapsto h_0\circ c$ from the centraliser onto the set of conjugacies was observed by Rocha and Varandas \cite{RV18} for structurally stable diffeomorphisms where it is used to show that discreteness of the $C^{0}$-centraliser is a topological invariant. Proposition~\ref{prop:closed-homeo} is the same observation for continuous maps. The rest of this section draws the consequences for each topological property in turn.
\end{remark}

\begin{proposition}\label{prop:union-all}
Let $f\in\CH(X)$. The sets $[f,g]$ with $g\in[f]$ are pairwise disjoint and their union is $\HX(X)$. Consequently if $\CH(X)\neq\emptyset$ then
\[
\bigcup_{f\in\CH(X)}\ \bigcup_{g\in\CH(X)}[f,g]=\HX(X)
\]
and every homeomorphism of $X$ is a conjugacy from every chaotic map to one of its conjugates.
\end{proposition}

\begin{proof}
Let $h\in\HX(X)$ and $g=hfh^{-1}$. Conjugacy preserves transitivity and density of periodic points so $g\in\CH(X)$ and $hf=gh$ gives $h\in[f,g]$. If $h\in[f,g]\cap[f,g']$ then $g=hfh^{-1}=g'$. So the sets $[f,g]$ with $g\in[f]$ partition $\HX(X)$.
\end{proof}

\begin{proposition}\label{prop:dense-never}
Let $f,g\in\CH(X)$ be conjugate. The set $[f,g]$ is dense in $\HX(X)$ if and only if $[f,g]=\HX(X)$ if and only if $C(f)=\HX(X)$ if and only if $[f]=\{f\}$. These conditions imply that every nontrivial homeomorphism of $X$ moves every transitive point of $f$. In particular $[f,g]$ is not dense whenever $X$ admits a nontrivial homeomorphism that is the identity on a nonempty open set. This is the case for the interval and the circle and all finite graphs and all manifolds and the Cantor set.
\end{proposition}

\begin{proof}
$[f,g]$ is closed by Proposition~\ref{prop:closed-homeo} so it is dense only if it is all of $\HX(X)$. Since $[f,g]=h_0C(f)$ this holds if and only if $C(f)=\HX(X)$. If $C(f)=\HX(X)$ then $hfh^{-1}=f$ for every $h$ and $[f]=\{f\}$ and conversely $[f]=\{f\}$ means that every homeomorphism commutes with $f$. If $C(f)=\HX(X)$ then every homeomorphism is a symmetry of $f$ and a nontrivial symmetry fixes no transitive point by Lemma~\ref{lem:free}. A nontrivial homeomorphism $u$ that is the identity on a nonempty open set $U$ fixes the transitive points in $U$ which exist by Proposition~\ref{fact:baire}. So $C(f)\neq\HX(X)$. On the spaces listed there are nontrivial homeomorphisms supported in a small arc or ball or clopen set.
\end{proof}

\begin{proposition}\label{prop:nowhere-dense}
Let $f,g\in\CH(X)$ be conjugate. Then $[f,g]$ is nowhere dense in $\HX(X)$ if and only if $C(f)$ is not an open subgroup of $\HX(X)$. If $C(f)$ is countable and $\HX(X)$ is uncountable then $[f,g]$ is nowhere dense. If $C(f)$ is open then the sets $[f,g']$ with $g'\in[f]$ form a partition of $\HX(X)$ into open and closed sets.
\end{proposition}

\begin{proof}
A closed set is nowhere dense if and only if it has empty interior. Since left multiplication by $h_0$ is a homeomorphism of $\HX(X)$ the set $[f,g]=h_0C(f)$ has nonempty interior if and only if $C(f)$ has nonempty interior. A subgroup $G$ of a topological group with a nonempty open subset $U\subseteq G$ is open because $G=\bigcup_{c\in G}cU$. This proves the first assertion. Suppose $C(f)$ is countable and open. The cosets of $C(f)$ are pairwise disjoint nonempty open subsets of the separable space $\HX(X)$ so there are countably many of them and $\HX(X)$ is a countable union of countable sets. This contradicts the assumption that $\HX(X)$ is uncountable. The last assertion holds because the cosets of an open subgroup are open and their complements are unions of cosets.
\end{proof}

\begin{proposition}\label{prop:compact}
Let $f,g\in\CH(X)$ be conjugate. Then $[f,g]$ is compact if and only if $C(f)$ is compact and $[f,g]$ is locally compact if and only if $C(f)$ is locally compact. If $C(f)$ is compact then the evaluation map $c\mapsto c(x)$ at a transitive point $x$ is a homeomorphism of $C(f)$ onto a closed subset of $X$ and so $[f,g]$ is homeomorphic to a closed subset of $X$. In this case $[f,g]$ has covering dimension at most that of $X$ and it is totally disconnected when $X$ is.
\end{proposition}

\begin{proof}
By Proposition~\ref{prop:closed-homeo} the map $c\mapsto h_0\circ c$ is a homeomorphism of $C(f)$ onto $[f,g]$. Compactness and local compactness are preserved by homeomorphisms so $[f,g]$ has either property exactly when $C(f)$ has it. Now assume that $C(f)$ is compact and let $x$ be a transitive point of $f$ which exists by Proposition~\ref{fact:baire}. Define $e_x\colon C(f)\to X$ by $e_x(c)=c(x)$. This map is continuous because $d(c(x),c'(x))\le\sup_{y}d(c(y),c'(y))=D(c,c')$ so points that are close in the uniform metric have close values at $x$. It is injective. Indeed if $c(x)=c'(x)$ then the symmetry $c'^{-1}c$ of $f$ fixes the transitive point $x$ and by Lemma~\ref{lem:free} it is the identity so $c=c'$. A continuous injective map from a compact space into a Hausdorff space is a homeomorphism onto its image because it maps closed sets which are compact onto compact sets which are closed. The image $e_x(C(f))$ is compact and hence closed in $X$. Composing with the homeomorphism of Proposition~\ref{prop:closed-homeo} we get a homeomorphism of $[f,g]$ onto the closed subset $e_x(C(f))$ of $X$. Finally a closed subspace of a compact metric space has covering dimension at most that of the space and a subspace of a totally disconnected space is totally disconnected because its connected subsets are connected subsets of the whole space and hence points.
\end{proof}

\begin{proposition}\label{prop:connected}
Let $f,g\in\CH(X)$ be conjugate. Then $[f,g]$ is connected or path connected or locally connected or locally path connected or totally disconnected if and only if $C(f)$ has the same property. The connected component of $h_0$ in $[f,g]$ is $h_0C(f)_0$ where $C(f)_0$ is the identity component of $C(f)$ which is a closed normal subgroup and the components of $[f,g]$ are the sets $h_0cC(f)_0$ with $c\in C(f)$. The same holds for path components with the path component of the identity in place of $C(f)_0$.
\end{proposition}

\begin{proof}
Let $\Phi\colon C(f)\to[f,g]$ be the homeomorphism $c\mapsto h_0\circ c$ of Proposition~\ref{prop:closed-homeo}. Connectedness and path connectedness and local connectedness and local path connectedness and total disconnectedness are topological properties so $[f,g]$ has one of them exactly when $C(f)$ has it. For the description of the components recall two facts about a topological group $G$. The connected component $G_0$ of the identity is a closed normal subgroup. It is closed because the closure of a connected set is connected. It is a subgroup because for $a\in G_0$ the set $aG_0$ is connected and contains $a$ so $aG_0\subseteq G_0$ and likewise $G_0^{-1}\subseteq G_0$. It is normal because $gG_0g^{-1}$ is connected and contains the identity. The component of an element $c$ is $cG_0$ because left multiplication by $c$ is a homeomorphism of $G$ carrying the component of the identity onto the component of $c$. The same argument with paths in place of connected sets shows that the path component of the identity is a normal subgroup whose cosets are the path components. Apply this to $G=C(f)$. The homeomorphism $\Phi$ maps components onto components and $\Phi(\id)=h_0$ so the component of $h_0$ in $[f,g]$ is $\Phi(C(f)_0)=h_0C(f)_0$ and the component of $h_0c$ is $\Phi(cC(f)_0)=h_0cC(f)_0$. Every element of $[f,g]$ has the form $h_0c$ so these are all the components. The statement for path components follows in the same way.
\end{proof}

\begin{proposition}\label{prop:totally-disconnected}
Let $f\in\CH(X)$ and suppose that the set $\Per_n(f)$ of periodic points of period dividing $n$ is finite for every $n$. Then $C(f)$ and every $[f,g]$ are totally disconnected. If moreover $C(f)$ is compact then $[f,g]$ is finite or homeomorphic to a closed subset of the Cantor set.
\end{proposition}

\begin{proof}
Each $\Per_n(f)$ is closed and $c(\Per_n(f))=\Per_n(f)$ for every $c\in C(f)$ because $c$ maps periodic points to periodic points of the same period. The restriction map $r_n\colon C(f)\to\operatorname{Sym}(\Per_n(f))$ into the finite group of permutations of $\Per_n(f)$ is continuous for the discrete topology on the finite set because two symmetries that are closer than the minimal distance between the points of $\Per_n(f)$ induce the same permutation. The combined map $r=(r_n)_n\colon C(f)\to\prod_n\operatorname{Sym}(\Per_n(f))$ is continuous into a product of finite discrete spaces which is totally disconnected. It is injective since two symmetries that agree on every $\Per_n(f)$ agree on the dense set of periodic points and hence everywhere. A continuous injection into a totally disconnected space has totally disconnected domain because the image of a connected subset is connected and hence a point. The last assertion follows from Proposition~\ref{prop:compact} and the fact that a compact metrisable totally disconnected space is finite or homeomorphic to a closed subset of the Cantor set.
\end{proof}

\begin{proposition}\label{prop:expansive-topology}
Let $f\in\CH(X)$ be positively expansive or an expansive homeomorphism with constant $\delta$ and let $g\in[f]$ and $h_0\in[f,g]$. Let $\delta'>0$ be such that $d(y,y')<\delta'$ implies $d(h_0^{-1}(y),h_0^{-1}(y'))<\delta$. Then any two distinct elements of $[f,g]$ are at uniform distance at least $\delta'$. The set $[f,g]$ is countable and discrete and closed in $\HX(X)$ and it is compact if and only if it is finite. If $\HX(X)$ is uncountable then $[f,g]$ is nowhere dense.
\end{proposition}

\begin{proof}
Let $h,k\in[f,g]$ with $D(h,k)<\delta'$. Then $h_0^{-1}h$ and $h_0^{-1}k$ lie in $C(f)$ and $D(h_0^{-1}h,h_0^{-1}k)<\delta$ by the choice of $\delta'$. By Lemma~\ref{lem:expansive-countable} they are equal and so $h=k$. A $\delta'$-separated set is discrete and it is countable in a separable metric space and closed since it has no accumulation points. A discrete space is compact only if it is finite. The last assertion is Proposition~\ref{prop:nowhere-dense}.
\end{proof}

\begin{proposition}\label{prop:semiconjugacy-closure}
Let $f,g\in\CH(X)$ and let $S(f,g)=\{u\in C(X,X):u\circ f=g\circ u\}$ be the set of semiconjugacies. Then $S(f,g)$ is closed in $C(X,X)$ and the closure of $[f,g]$ in $C(X,X)$ is contained in $S(f,g)$. If $f_k\to f$ and $g_k\to g$ in $C(X,X)$ and $h_k\in[f_k,g_k]$ converge uniformly to $h$ then $h\in S(f,g)$ and $h\in[f,g]$ when $h$ is a homeomorphism. If $f$ is positively expansive or an expansive homeomorphism and $g\in[f]$ then $S(f,g)$ is countable and discrete and $[f,g]$ is closed in $C(X,X)$.
\end{proposition}

\begin{proof}
The maps $(f,g,u)\mapsto u\circ f$ and $(f,g,u)\mapsto g\circ u$ are continuous on $C(X,X)^{3}$ by Definition~\ref{def:spaces} and $\{(f,g,u):uf=gu\}$ is the closed set where they agree. Its sections are the sets $S(f,g)$ which are therefore closed and the limit statement follows. The proof of Lemma~\ref{lem:expansive-countable} uses only that the maps commute with $f$ and not that they are invertible so two elements of $S(f,f)$ at distance less than $\delta$ coincide. For $g\in[f]$ and $h_0\in[f,g]$ the map $u\mapsto h_0^{-1}u$ carries $S(f,g)$ into $S(f,f)$ and is uniformly continuous so $S(f,g)$ is $\delta'$-separated with $\delta'$ as in Proposition~\ref{prop:expansive-topology}. A separated subset of a separable metric space is countable and discrete and every subset of it is closed in it. So $[f,g]$ is closed in the closed set $S(f,g)$ and hence in $C(X,X)$.
\end{proof}

\begin{proposition}\label{prop:interval-antipodal}
Let $f,g\in\CH(\I)$ be piecewise monotone and conjugate with $[f,g]=\{h,h'\}$ and $h\neq h'$. Then $D(h,h')=1$ which is the diameter of $\HX(\I)$ and $h$ and $h'$ agree at exactly one point and its image is a fixed point of $g$.
\end{proposition}

\begin{proof}
By Theorem~\ref{thm:interval-sym} $|C(f)|\le2$ and by Proposition~\ref{prop:finite-subgroup} $h'=hr$ with $r$ the decreasing symmetry of $f$. By Lemma~\ref{lem:reversing-interval} $r$ is a decreasing involution with a unique fixed point $c$ which is a fixed point of $f$ and $r$ exchanges $0$ and $1$. So $h'(0)=h(1)$ and since $h$ maps $\{0,1\}$ onto itself $|h(0)-h'(0)|=|h(0)-h(1)|=1$. Thus $D(h,h')\ge1$ and $D\le1$ holds for any two self-maps of $\I$. The maps $h$ and $hr$ agree exactly at the fixed points of $r$ which is the single point $c$ and $g(h(c))=h(f(c))=h(c)$.
\end{proof}

\begin{proposition}\label{prop:circle-topology}
Let $f,g\in\CH(\Sone)$ be conjugate piecewise monotone maps with turning points or coverings. Then $[f,g]$ is finite with $k$ or $2k$ elements where $k$ is the order of $C^{+}(f)$. The elements of $[f,g]$ with the orientation of a fixed $h_0\in[f,g]$ form the set $h_0C^{+}(f)$ and if $[f,g]$ contains elements of both orientations then it contains exactly $k$ of each.
\end{proposition}

\begin{proof}
$C(f)$ is finite of order $k$ or $2k$ by Proposition~\ref{prop:gcd} and Lemma~\ref{lem:reversing-circle} and Proposition~\ref{prop:coverings}. The map $c\mapsto h_0c$ of Proposition~\ref{prop:closed-homeo} preserves or reverses orientation according to $h_0$ and so it maps $C^{+}(f)$ onto the elements of $[f,g]$ with the orientation of $h_0$ and the other coset of $C^{+}(f)$ when present onto the elements of the opposite orientation.
\end{proof}

\begin{remark}
The propositions of this section show that the topology of $[f,g]$ is that of $C(f)$ and that for the maps studied in this paper it is as simple as possible. For piecewise monotone interval and circle maps and for coverings $[f,g]$ is a finite discrete set and for expansive maps it is a countable discrete closed set even in $C(X,X)$. The statement that does not reduce to $C(f)$ is Proposition~\ref{prop:union-all} which says that the family of all sets $[f,g]$ exhausts the homeomorphism group. In Section~\ref{sec:sets} we study the complementary question of how the pairs $(f,g)$ with a prescribed size of $[f,g]$ are distributed in the space of pairs of chaotic maps.
\end{remark}

\section{The interval and spaces built from it}\label{sec:interval}
We begin with the tent map and the logistic map and then determine the possible numbers of conjugacies on intervals and on disjoint unions of intervals and on the $n$-od and on the real line.

The simplest instance of the counting question is the pair of the tent map $T(x)=1-|2x-1|$ and the logistic map $L(x)=4x(1-x)$. It is known that $h(x)=\sin^{2}(\pi x/2)$ conjugates $T$ to $L$. The following elementary argument shows that there is no other conjugacy and it contains in miniature the ideas of the whole series. Suppose $h'$ is a second conjugacy. Then $r=h^{-1}h'$ is a nontrivial symmetry of $T$. We derive a contradiction from the way $r$ must permute the fibres of $T$.

\begin{proposition}\label{prop:tent-logistic}
$[T,L]=\{h\}$ with $h(x)=\sin^{2}(\pi x/2)$. More generally $C(T)=\{\id\}$ and every map conjugate to $T$ is conjugate to it in exactly one way.
\end{proposition}

\begin{proof}
A direct computation gives
\[
h(T(x))=\sin^{2}(\pi T(x)/2)=\sin^{2}(\pi x)=4\sin^{2}(\pi x/2)\cos^{2}(\pi x/2)=L(h(x))
\]
so $h\in[T,L]$. By Proposition~\ref{prop:finite-subgroup} it suffices to show $C(T)=\{\id\}$. Let $r\in C(T)$. For $y\in[0,1)$ the fibre $T^{-1}(y)$ has two points and $T^{-1}(1)=\{1/2\}$ has one point. Since $rT=Tr$ the homeomorphism $r$ maps $T^{-1}(y)$ bijectively onto $T^{-1}(r(y))$. So $r(1)$ is a point with a single preimage and $r(1)=1$. Then $r(1/2)=1/2$ because $1/2$ is the only preimage of $1$. Also $r(0)=r(T(1))=T(r(1))=T(1)=0$. A homeomorphism of $[0,1]$ fixing $0$ and $1$ is increasing. Now let $D_k=T^{-k}(1/2)$ which is the set of odd multiples of $2^{-k-1}$. Since $r$ fixes $1/2$ and commutes with $T$ it maps $D_k$ bijectively onto itself. An increasing bijection of a finite subset of $\R$ onto itself is the identity. So $r$ fixes every point of $\bigcup_kD_k$ which is the set of dyadic rationals in $(0,1)$. This set is dense and $r$ is continuous. Hence $r=\id$. The last assertion follows from Proposition~\ref{prop:finite-subgroup}.
\end{proof}

\begin{remark}
The proof uses three facts. A symmetry permutes the fibres of the map. The order of the interval forces a symmetry that fixes the end points to be increasing. An increasing symmetry that permutes a dense set of finite invariant sets is the identity. In Theorem~\ref{thm:interval-sym} these three facts are turned into the theorem that no piecewise monotone chaotic interval map has a nontrivial increasing symmetry. On the circle the second fact fails because a rotation fixes no point and this is the source of all the examples with many conjugacies in Section~\ref{sec:circle}.
\end{remark}

\begin{theorem}\label{thm:interval-count}
Let $J$ be a nondegenerate interval of $\R$ and let $f,g\colon J\to J$ be continuous. Then $|[f,g]|\in\{0,1,2,\infty\}$. For $J=I=[0,1]$ the values $0$ and $1$ and $2$ occur for chaotic maps.
\end{theorem}

\begin{proof}
The first assertion is Proposition~\ref{prop:finite-subgroup} together with Lemma~\ref{lem:finite-order}. The tent map is rigid by Proposition~\ref{prop:parity} and conjugate to $L$ by $h(x)=\sin^{2}(\pi x/2)$ by Proposition~\ref{prop:tent-logistic}. So $|[T,L]|=1$. The map $T_3$ satisfies $T_3(1-x)=1-T_3(x)$ and so $x\mapsto1-x$ is a nontrivial symmetry. By Proposition~\ref{prop:parity} $|C(T_3)|=2$ and $|[T_3,g]|=2$ for every conjugate $g$ of $T_3$. Finally $T$ and $T_3$ are not conjugate because a conjugacy maps laps to laps and $T$ has two laps while $T_3$ has three.
\end{proof}

\begin{remark}
The proof exhibits the three values. The value $1$ occurs for the tent map $T(x)=1-|2x-1|$ and the logistic map $L(x)=4x(1-x)$. The value $2$ occurs for the three-lap tent map $T_3(x)=\operatorname{dist}(3x,2\Z)$ and any of its conjugates. The value $0$ occurs for the pair $T$ and $T_3$.
\end{remark}

\begin{lemma}\label{lem:pattern}
Let $f,g\in\CH(\I)$ be piecewise monotone and $h\in[f,g]$. Then $f$ and $g$ have the same number of laps. If $h$ is increasing then $h$ maps the $i$-th lap of $f$ onto the $i$-th lap of $g$ and $f$ and $g$ have the same orientation pattern. If $h$ is decreasing then $h$ maps the $i$-th lap of $f$ onto the $(n+1-i)$-th lap of $g$ and the orientation pattern of $g$ is the reverse of that of $f$.
\end{lemma}

\begin{proof}
By Lemma~\ref{lem:sym-fibres} applied to the relation $g=hfh^{-1}$ the homeomorphism $h$ maps turning points of $f$ to turning points of $g$ and conversely so both maps have $n$ laps and $h$ maps laps onto laps preserving their order if it is increasing and reversing it if it is decreasing. On the lap $h(I_i)$ the map $g=hfh^{-1}$ is the composite of the monotone maps $h^{-1}$ and $f|_{I_i}$ and $h$ and so it is increasing exactly when an even number of these three maps is decreasing. If $h$ is increasing this means that $g$ on $h(I_i)$ has the orientation of $f$ on $I_i$. If $h$ is decreasing then $h^{-1}$ and $h$ are both decreasing and again $g$ on $h(I_i)$ has the orientation of $f$ on $I_i$ but $h(I_i)$ is the $(n+1-i)$-th lap so the pattern is reversed.
\end{proof}

\begin{lemma}\label{lem:fb-class}
Let $f\in\CH(\I)$ be full-branch with $n\ge2$ laps. Then $h(f)=\log n$ and $f$ is conjugate by an increasing homeomorphism to $T_n$ if its first lap is increasing and to $1-T_n$ otherwise. If $n$ is even then $\rho T_n\rho=1-T_n$ so all chaotic full-branch maps with $n$ laps are conjugate to $T_n$ and any two of them are conjugate in exactly one way. If $n$ is odd then $T_n$ and $1-T_n$ are not conjugate.
\end{lemma}

\begin{proof}
The laps of $f^{k+1}=f^{k}\circ f$ are the sets $P\cap f^{-1}(P')$ with $P$ a lap of $f$ and $P'$ a lap of $f^{k}$ and each of them is mapped by $f$ onto $P'$ and then by $f^{k}$ onto $\I$. So $f^{k}$ is full-branch with $n^{k}$ laps and $h(f)=\lim_k\frac1k\log n^{k}=\log n$ by Proposition~\ref{fact:parry}. By Proposition~\ref{fact:parry} there is an increasing homeomorphism $\varphi$ such that $g=\varphi f\varphi^{-1}$ is piecewise linear of constant slope $\pm n$. The map $g$ is full-branch with $n$ laps and the same orientation pattern as $f$ by Lemma~\ref{lem:pattern}. A lap of $g$ is mapped onto $\I$ with slope $\pm n$ so it has length $1/n$ and the laps of $g$ are the intervals $[(i-1)/n,i/n]$ on which $g$ takes the values $0$ and $1$ alternately at the end points. If the first lap is increasing this forces $g=T_n$ and otherwise $g=1-T_n$. For even $n$ we have $T_n(1-x)=\operatorname{dist}(n-nx,2\Z)=\operatorname{dist}(nx,2\Z)=T_n(x)$ because $n\in2\Z$ and so $\rho T_n\rho(x)=1-T_n(1-x)=1-T_n(x)$. Hence $1-T_n$ is conjugate to $T_n$ and all chaotic full-branch maps with $n$ laps are conjugate to $T_n$ and the conjugacy is unique because $T_n$ is rigid by Proposition~\ref{prop:parity}. For odd $n$ the patterns of $T_n$ and $1-T_n$ are $(+,-,\dots,+)$ and $(-,+,\dots,-)$. The first is its own reverse and differs from the second so by Lemma~\ref{lem:pattern} neither an increasing nor a decreasing conjugacy can exist.
\end{proof}

\begin{example}\label{ex:unique-interval}
The following pairs of chaotic interval maps have exactly one conjugacy. In each case the first map is rigid by Proposition~\ref{prop:parity} or Theorem~\ref{thm:interval-sym} and the second is conjugate to it so Proposition~\ref{prop:finite-subgroup} applies.
\begin{enumerate}
\item The tent map $T$ and the logistic map $L$ with the conjugacy $\sin^{2}(\pi x/2)$.
\item The tent map $T$ and any conjugate $\psi T\psi^{-1}$ with $\psi\in\HX(\I)$ such as $y\mapsto T(\sqrt y)^{2}$ for $\psi(x)=x^{2}$ or $y\mapsto T(y^{1/p})^{p}$ for $p>0$.
\item The logistic map $L$ and any skew tent map $x\mapsto x/a$ on $[0,a]$ and $(1-x)/(1-a)$ on $[a,1]$ with $0<a<1$. The skew tent map is full-branch with two laps so it is chaotic by Lemma~\ref{lem:fb-leo} and rigid and it is conjugate to $L$ by Lemma~\ref{lem:fb-class}. The same holds for the map $x\mapsto4x(1-x)$ composed with any increasing homeomorphism on the left and its inverse on the right and for the map $x\mapsto\sin^{2}(\pi x)$ which is full-branch unimodal.
\item Any two chaotic full-branch maps with the same even number of laps by Lemma~\ref{lem:fb-class}. For instance the four-lap map $T_4(x)=\operatorname{dist}(4x,2\Z)$ of Definition~\ref{def:interval} and the second iterate $L^{2}(x)=16x(1-x)(1-2x)^{2}$ of the logistic map which is full-branch with four laps as a conjugate of $T^{2}$. Or the Chebyshev polynomial $Q_4(x)=8x^{4}-8x^{2}+1$ on $[-1,1]$ rescaled to $\I$ and the piecewise linear map through $(0,0)$ and $(1/5,1)$ and $(2/5,0)$ and $(3/5,1)$ and $(1,0)$ whose slopes are $5$ and $-5$ and $5$ and $-5/2$. Both are full-branch with four laps and chaotic by Lemma~\ref{lem:fb-leo} since $Q_4(\cos\theta)=\cos4\theta$ shows that $Q_4$ rescaled is conjugate to $T_4$ by $t\mapsto\cos\pi t$. Or $L^{m}$ and $T^{m}$ and $Q_{2m}$ for every $m\ge1$ which are full-branch with $2^{m}$ or $2m$ laps.
\item Two chaotic unimodal maps of equal entropy such as the core of a chaotic logistic map $x\mapsto ax(1-x)$ rescaled to $\I$ and the map $\tau_s$ with $\log s$ the entropy of that logistic map. See Lemma~\ref{lem:unimodal-class}.
\item The three-lap piecewise linear map $M$ through $(0,0)$ and $(1/3,1)$ and $(2/3,0)$ and $(1,2/3)$ and its conjugates. Its slopes are $3$ and $-3$ and $2$ and it maps the partition intervals $A=[0,1/3]$ and $B=[1/3,2/3]$ onto $\I$ and $C=[2/3,1]$ onto $A\cup B$. A lap of $M^{n}$ is mapped by $M^{n}$ onto a union of partition intervals so every nonempty open interval contains a lap of $M^{n}$ for large $n$ by expansion and is mapped onto $\I$ by $M^{n+2}$. So $M$ is locally eventually onto and chaotic as in Lemma~\ref{lem:fb-leo}. It is rigid: a decreasing symmetry $r$ exchanges the end points so $r(0)=1$ but $r(0)=r(M(0))=M(r(0))=M(1)=2/3$.
\end{enumerate}
\end{example}

\begin{example}\label{ex:infinite-interval}
Whether a chaotic map of the closed interval can have infinitely many conjugacies to one of its conjugates is not known to us by Theorem~\ref{thm:interval-count}. On the open interval $(0,1)$ which is homeomorphic to $\R$ the answer is yes: transporting the map $F$ of Proposition~\ref{prop:real-line} by a homeomorphism $\R\to(0,1)$ gives a chaotic map of $(0,1)$ with infinitely many symmetries. On the Cantor set the two-sided full shift $\sigma$ satisfies $|[\sigma,\sigma]|=\aleph_0$ by Lemma~\ref{lem:homeo-infinite} and Lemma~\ref{lem:expansive-countable} and the same holds for every mixing shift of finite type. On the torus every hyperbolic automorphism $A$ is an expansive chaotic homeomorphism and $|[A,A]|=\aleph_0$ with $C(A)$ containing all powers of $A$ and the map $x\mapsto-x$. On a product $Y\times Z$ where $Y$ carries a chaotic homeomorphism $f$ and $Z$ a mixing chaotic map $g$ with $f\times g$ chaotic the pair $(f\times g,f\times g)$ lies in $[\infty]$ by Proposition~\ref{prop:sets-products}.
\end{example}

\begin{remark}
Whether the value $\infty$ occurs on $I$ is not known to us. By Lemma~\ref{lem:finite-order} this is the question whether some chaotic interval map admits a nontrivial increasing symmetry or infinitely many decreasing ones. For piecewise monotone maps the answer is negative by Theorem~\ref{thm:interval-sym}. On the real line the value $\infty$ does occur by Proposition~\ref{prop:real-line} below.
\end{remark}

\begin{proposition}\label{prop:expansive-count}
Let $X$ be a compact metric space and let $f\in\CH(X)$ be positively expansive or an expansive homeomorphism. Then $|[f,g]|$ is $0$ or finite or $\aleph_0$ for every $g$. If $f$ is a homeomorphism then $|[f,g]|\in\{0,\aleph_0\}$.
\end{proposition}

\begin{proof}
Let $f$ be positively expansive or an expansive homeomorphism. By Lemma~\ref{lem:expansive-countable} the centraliser $C(f)$ is countable. By Proposition~\ref{prop:finite-subgroup} the set $[f,g]$ is empty or a coset of $C(f)$ and a coset of a countable group is countable. So $|[f,g]|$ is $0$ or a finite number or $\aleph_0$. If $f$ is moreover a homeomorphism then $C(f)$ is infinite by Lemma~\ref{lem:homeo-infinite} and countable by the first part so $|C(f)|=\aleph_0$ and $|[f,g]|\in\{0,\aleph_0\}$.
\end{proof}

The $n$-od realises the number $n$ by rotating $n$ arms glued at a point. Rotating $n$ disjoint copies of a space does the same and allows a complete count on disjoint unions of intervals. For a compact metric space $Y$ and $n\ge1$ let $Y\times\Z_n$ be the disjoint union of $n$ copies of $Y$ indexed by $\Z_n$ with the metric of $Y$ on each copy and distance $\operatorname{diam}(Y)+1$ between points of different copies. For continuous maps $u_0,\dots,u_{n-1}\colon Y\to Y$ let
\[
F_u\colon Y\times\Z_n\to Y\times\Z_n,\qquad F_u(y,j)=(u_j(y),j+1).
\]
A continuous map $g\colon Y\to Y$ is locally eventually onto if for every nonempty open $U$ there is $k$ with $g^{k}(U)=Y$. Such maps are topologically mixing.

\begin{lemma}\label{lem:composites}
Let $Y=\I$ and let $u_0,\dots,u_{n-1}$ be full-branch piecewise expanding interval maps. This means that each $u_i$ is piecewise monotone with each lap mapped homeomorphically onto $\I$ and $|u_i(x)-u_i(y)|\ge\lambda|x-y|$ for $x$ and $y$ in one lap with $\lambda>1$. Then every composite $w=u_{j-1}\circ\dots\circ u_{j+1}\circ u_j$ is full-branch piecewise expanding and locally eventually onto and lies in $\CH(\I)$ with dense periodic points. The maps $T_m(x)=\operatorname{dist}(mx,2\Z)$ with $m\ge2$ are full-branch piecewise expanding.
\end{lemma}

\begin{proof}
If $u$ and $u'$ are full-branch piecewise expanding then the laps of $u'\circ u$ are the sets $P\cap u^{-1}(P')$ with $P$ a lap of $u$ and $P'$ a lap of $u'$. Each of them is an interval mapped by $u$ homeomorphically onto $P'$ and then by $u'$ homeomorphically onto $\I$ and distances are expanded by at least $\lambda\lambda'$. By induction every composite $w$ is full-branch piecewise expanding. A full-branch piecewise expanding map is locally eventually onto by Lemma~\ref{lem:fb-leo} and it has dense periodic points because $w^{k}(U)=\I\supseteq U$ gives a fixed point of $w^{k}$ in $U$ by the intermediate value theorem. So $w\in\CH(\I)$. The last assertion is clear from the formula.
\end{proof}

\begin{lemma}\label{lem:union-chaotic}
Let $Y$ be a compact metric space and let the $u_j$ be surjective and such that every cyclic composite $v_j=u_{j-1}\circ\dots\circ u_{j+1}\circ u_j$ is locally eventually onto with dense periodic points. Then $F_u\in\CH(Y\times\Z_n)$. Conversely if $Y$ is connected and $F\in\CH(Y\times\Z_n)$ then $F$ maps every copy of $Y$ into a copy of $Y$ and induces a cyclic permutation of order $n$ of the copies and the restriction of $F^{n}$ to each copy is a chaotic map of $Y$.
\end{lemma}

\begin{proof}
$F_u^{n}(y,j)=(v_j(y),j)$ with $v_j=u_{j-1}\circ\dots\circ u_{j+1}\circ u_j$. Let $U$ be a nonempty open subset of copy $j$ and $V$ a nonempty open subset of copy $j'$. For large $k$ we have $v_j^{k}(U)=Y$ and then $F_u^{kn+(j'-j)}(U)$ is the image of $Y$ under $u_{j'-1}\circ\dots\circ u_j$ which is $Y$ by surjectivity. So the orbit of $U$ meets $V$ and $F_u$ is transitive. Periodic points of $v_j$ are dense by hypothesis and $(y,j)$ is periodic for $F_u$ when $y$ is periodic for $v_j$. So $F_u$ is chaotic.

For the converse let $Y$ be connected and $F\in\CH(Y\times\Z_n)$. The copies are the components. The image of a component is connected and lies in one component. So $F$ induces a map $\pi$ of $\Z_n$. If $\pi$ were not surjective some copy would be missed by all forward images of all other copies and $F$ would not be transitive. So $\pi$ is a permutation and if it had more than one cycle the union of the copies in one cycle would be a proper open invariant set contradicting transitivity. Hence $\pi$ is an $n$-cycle and $F^{n}$ maps each copy into itself. For nonempty open $U,V$ in copy $j$ there is $k$ with $F^{k}(U)\cap V\neq\emptyset$ and $k$ is divisible by $n$ because $F^{k}(U)$ lies in copy $\pi^{k}(j)$. So $F^{n}$ is transitive on copy $j$ and its periodic points are dense there because a periodic point of $F$ in copy $j$ is periodic for $F^{n}$.
\end{proof}

\begin{lemma}\label{lem:union-centraliser}
Let $Y$ be connected and $F=F_u\in\CH(Y\times\Z_n)$. Then every $h\in C(F)$ has the form $h(y,j)=(h_j(y),j+c)$ with $c\in\Z_n$ and $h_j\in\HX(Y)$ and the relations
\[
h_{j+1}\circ u_j=u_{j+c}\circ h_j\qquad(j\in\Z_n).
\]
The map $h\mapsto c$ is a homomorphism $C(F)\to\Z_n$ whose image consists of those $c$ for which $u_{j+c}$ is conjugate to $u_j$ for all $j$ and whose kernel $K$ embeds into $C(v_0)$ via $h\mapsto h_0$ where $v_0=u_{n-1}\circ\dots\circ u_0$. The element $h$ is determined by $c$ and $h_0$.
\end{lemma}

\begin{proof}
$h$ permutes the components and commutes with the cyclic permutation induced by $F$ so it induces a rotation $j\mapsto j+c$ of $\Z_n$ and $h(y,j)=(h_j(y),j+c)$ with homeomorphisms $h_j$ of $Y$. The identity $hF=Fh$ reads $(h_{j+1}(u_j(y)),j+1+c)=(u_{j+c}(h_j(y)),j+c+1)$ which is the relation. The map $h\mapsto c$ is a homomorphism since the rotations compose. If $c$ is in the image then $u_{j+c}=h_{j+1}u_jh_j^{-1}$ is conjugate to $u_j$. For $h$ in the kernel we have $c=0$ and $h_{j+1}u_j=u_jh_j$ and composing these relations around the cycle gives $h_0v_0=v_0h_0$ so $h_0\in C(v_0)$. The relations determine $h_{j+1}$ from $h_j$ because $u_j$ is surjective: $h_{j+1}$ is given on $u_j(Y)=Y$ by $h_{j+1}(u_j(y))=u_{j+c}(h_j(y))$. So $h$ is determined by $c$ and $h_0$ and the kernel embeds into $C(v_0)$.
\end{proof}

\begin{theorem}\label{thm:unions}
Let $X=\I\times\Z_n$ be the disjoint union of $n$ intervals. Then
\[
N(X)\cap\{1,2,3,\dots\}=\{k,2k: k\ge1,\ k\mid n\}
\]
and $0\in N(X)$. Moreover $|[F,G]|\in\{0\}\cup\{k,2k:k\mid n\}\cup\{\infty\}$ for all $F,G\in\CH(X)$.
\end{theorem}

\begin{proof}
Let $F\in\CH(X)$. By Lemma~\ref{lem:union-chaotic} $F$ cyclically permutes the $n$ intervals and after relabelling the copies along the cycle $F=F_u$ for suitable continuous surjections $u_j\colon\I\to\I$ with $v_0=u_{n-1}\circ\dots\circ u_0$ chaotic. By Lemma~\ref{lem:union-centraliser} there is a homomorphism $C(F)\to\Z_n$ with image of some order $k$ dividing $n$ and kernel $K$ embedded in $C(v_0)$. By Lemma~\ref{lem:finite-order} applied to the chaotic interval map $v_0$ the group $C(v_0)$ has order $1$ or $2$ or is infinite. Hence $|C(F)|=k|K|\in\{k,2k,\infty\}$ with $k\mid n$ and Proposition~\ref{prop:finite-subgroup} gives the last assertion.

For the realisation let $k\mid n$ and $p=n/k$. Define $u_j=T_3$ if $p$ divides $j$ and $u_j=T_2=T$ otherwise when $p\ge2$ and $u_j=T$ for all $j$ when $p=1$. All cyclic composites of the $u_j$ are locally eventually onto with dense periodic points by Lemma~\ref{lem:composites} and so $F_u\in\CH(X)$ by Lemma~\ref{lem:union-chaotic}. The sequence $(u_j)$ has minimal period $p$ and $u_{j+c}$ is conjugate to $u_j$ for all $j$ if and only if $p$ divides $c$ because $T$ and $T_3$ have different numbers of laps and conjugate interval maps have the same number of laps. The rotations $(y,j)\mapsto(y,j+c)$ with $p\mid c$ commute with $F_u$ since $u_{j+c}=u_j$. So the image of $C(F_u)\to\Z_n$ is exactly the subgroup of order $k$. The composite $v_0$ is a full-branch map with $3^{n/p}\cdot2^{n-n/p}$ laps when $p\ge2$ which is even and with $2^{n}$ laps when $p=1$. Full-branch maps with an even number of laps are rigid by Proposition~\ref{prop:parity}. So $K$ is trivial and $|C(F_u)|=k$. To realise $2k$ define $u_j=T_3$ if $p\mid j$ and $u_j=T_5$ otherwise when $p\ge2$ and $u_j=T_3$ for all $j$ when $p=1$. Again the image of $C(F_u)\to\Z_n$ has order exactly $k$ since $T_3$ and $T_5$ have different numbers of laps. The maps $T_3$ and $T_5$ commute with the reflection $\rho(x)=1-x$ because $T_m(1-x)=1-T_m(x)$ for odd $m$. So $h(y,j)=(\rho(y),j)$ lies in $K$ and $K$ has at least two elements. The composite $v_0$ is full-branch with an odd number of laps so $|C(v_0)|\le2$ by Theorem~\ref{thm:interval-sym} and $|C(v_0)|=2$ since $\rho\in C(v_0)$. Hence $|K|=2$ and $|C(F_u)|=2k$. The value $0$ occurs for $F_u$ and $F_{u'}$ with different numbers of laps of $v_0$.
\end{proof}

\begin{theorem}\label{thm:products-finite}
Let $Y$ be a compact connected metric space and let $g\in\CH(Y)$ be such that $g^{n}$ is locally eventually onto with dense periodic points and $C(g^{n})=C(g)$ is finite. Then $F_g\in\CH(Y\times\Z_n)$ and $C(F_g)\cong C(g)\times\Z_n$. Hence $n|C(g)|\in N(Y\times\Z_n)$.
\end{theorem}

\begin{proof}
$F_g$ is chaotic by Lemma~\ref{lem:union-chaotic}. Let $h\in C(F_g)$ with rotation $c$ and components $h_j$. The relations of Lemma~\ref{lem:union-centraliser} read $h_{j+1}g=gh_j$. Composing around the cycle gives $h_j\in C(g^{n})=C(g)$ for every $j$. Then $h_{j+1}g=gh_j=h_jg$ and surjectivity of $g$ gives $h_{j+1}=h_j$. So all $h_j$ equal one element $a\in C(g)$ and $h(y,j)=(a(y),j+c)$. Conversely every such map commutes with $F_g$. The assignment $h\mapsto(a,c)$ is an isomorphism $C(F_g)\to C(g)\times\Z_n$.
\end{proof}

\begin{example}
For $Y=\I$ and $g=T$ we get $C(F_T)\cong\Z_n$ on $n$ intervals and for $g=T_3$ we get $C(F_{T_3})\cong\Z_2\times\Z_n$ of order $2n$ using that $T^{n}$ is full-branch with an even number of laps and hence rigid by Proposition~\ref{prop:parity} while $T_3^{n}$ is full-branch with an odd number of laps and commutes with $\rho$ so that $C(T_3^{n})=\{\id,\rho\}=C(T_3)$ by Theorem~\ref{thm:interval-sym}. For $Y=\Sone$ and $g=E_d$ the hypothesis fails since $E_d^{n}=E_{d^{n}}$ has the larger centraliser of order $2|d^{n}-1|$ by Proposition~\ref{prop:coverings}. For $Y=\Sone$ and $g=V_m$ of Theorem~\ref{thm:circle-all-n} the hypothesis $C(V_m^{n})=C(V_m)$ holds whenever $V_m^{n}$ is piecewise monotone of degree $1$ with $m$ local maxima of $V_m^{n}$ up to the count in Proposition~\ref{prop:gcd} which gives $|C^{+}(V_m^{n})|$ dividing the number of local maxima of $V_m^{n}$ and we do not pursue this.
\end{example}

\begin{remark}
Theorem~\ref{thm:unions} is the exact analogue for $n$ disjoint intervals of Theorem~\ref{thm:interval-count} for one interval. The possible finite numbers of conjugacies are the orders $k$ and $2k$ of the groups $\Z_k$ and $\Z_2\times\Z_k$ with $k\mid n$ and all of them occur. The cyclic part comes from rotating the intervals and the factor $2$ from the reflection of the interval exactly as the dihedral factor on the circle comes from $\kappa$. Whether $\infty$ occurs on $\I\times\Z_n$ is the same question as for the interval. For $n$ disjoint circles the same method gives $|C(F)|=k\cdot|C(v_0)|$ with $v_0$ a chaotic circle map and $k\mid n$ and the circle results of Section~\ref{sec:circle} then show that every product of a divisor of $n$ with a number of the form $m$ or $2m$ occurs.
\end{remark}

For $n\ge1$ let $X_n$ be the $n$-od: the quotient of $\I\times\{0,1,\dots,n-1\}$ obtained by identifying the points $(0,j)$, $0\le j<n$, to a single point $o$, with the quotient metric. We write $(x,j)$ for the point at distance $x$ from $o$ on the $j$-th arm and read the arm index modulo $n$. Thus $X_1=\I$, $X_2$ is an interval with $o$ as its midpoint, and for $n\ge3$ the point $o$ is the unique point whose removal disconnects $X_n$ into $n$ components. Define
\[
f_n\colon X_n\to X_n,\qquad f_n(x,j)=(T(x),j+1).
\]
This is well defined because $T(0)=0$, so that $f_n(o)=o$ whatever arm is used, and continuous because it is continuous on each closed arm and the arms cover $X_n$.

\begin{lemma}\label{lem:nod-chaotic}
$f_n\in\CH(X_n)$, and $f_n^{n}$ acts on each arm as the tent iterate $T^{n}$.
\end{lemma}

\begin{proof}
By induction $f_n^{k}(x,j)=(T^{k}(x),j+k)$, so $f_n^{n}(x,j)=(T^{n}(x),j)$. Let $U\subseteq X_n$ be nonempty open; shrinking $U$ we may assume $U=\{(x,j):x\in U_0\}$ for a fixed arm $j$ and a nonempty open $U_0\subseteq(0,1]$. Since $T$ is locally eventually onto (Lemma~\ref{lem:fb-leo}), $T^{kn}(U_0)=\I$ for some $k$, so $f_n^{kn}(U)$ is the whole arm $j$, and $f_n^{kn+i}(U)$ is the whole arm $j+i$ for $0\le i<n$; thus the orbit of $U$ meets every open set and $f_n$ is transitive. Periodic points of $T^{n}$ are dense in $\I$ (Lemma~\ref{lem:fb-leo}), and $(x,j)$ is periodic for $f_n$ whenever $x$ is periodic for $T^{n}$; so periodic points of $f_n$ are dense.
\end{proof}

\begin{lemma}\label{lem:nod-symmetries}
Let $n\ge3$ and $h\in\HX(X_n)$. Then $h(o)=o$, and there are a permutation $\pi$ of $\Z/n\Z$ and homeomorphisms $h_j\in\HX^{+}(\I)$ with $h(x,j)=(h_j(x),\pi(j))$.
\end{lemma}

\begin{proof}
A homeomorphism preserves the number of components of the complement of a point, and $o$ is the only point of $X_n$ whose complement has $n\ge3$ components (an interior point of an arm has two, an end point one). So $h(o)=o$, and $h$ permutes the components of $X_n\setminus\{o\}$, which are the open arms; let $\pi(j)$ be the index of the arm containing the image of the $j$-th open arm. The restriction of $h$ to the closed $j$-th arm is a homeomorphism onto the closed $\pi(j)$-th arm fixing $o$, so in the coordinate $x$ it is an increasing homeomorphism $h_j$ of $\I$.
\end{proof}

\begin{proposition}\label{prop:nod}
For every $n\ge1$, $C(f_n)=\{r_c: c\in\Z/n\Z\}$ with $r_c(x,j)=(x,j+c)$, a cyclic group of order $n$. Hence $|[f_n,g]|=n$ for every $g\in[f_n]$, and $n\in N(X_n)$.
\end{proposition}

\begin{proof}
Each $r_c$ is a homeomorphism of $X_n$ (it is an isometry permuting the arms) and $r_cf_n(x,j)=(T(x),j+1+c)=f_nr_c(x,j)$, so $\{r_c\}\subseteq C(f_n)$, and the $r_c$ are pairwise distinct. For $n=1$, $f_1=T$ is rigid (Proposition~\ref{prop:parity}). For $n=2$, $X_2$ is an interval and $f_2$ is piecewise monotone with four laps and the decreasing symmetry $r_1$, so $|C(f_2)|=2$ by Theorem~\ref{thm:interval-sym}. Let $n\ge3$ and $h\in C(f_n)$; write $h(x,j)=(h_j(x),\pi(j))$ as in Lemma~\ref{lem:nod-symmetries}. Since $h$ commutes with $f_n^{n}$, which is $(x,j)\mapsto(T^{n}(x),j)$ by Lemma~\ref{lem:nod-chaotic}, comparing first coordinates gives $h_jT^{n}=T^{n}h_j$ for every $j$, that is, $h_j\in C(T^{n})$. By Lemma~\ref{lem:fb-leo} the map $T^{n}$ is full-branch with $2^{n}$ laps and so it is rigid by Proposition~\ref{prop:parity}. So $h_j=\id$ for all $j$ and $h(x,j)=(x,\pi(j))$. Now $hf_n(x,j)=(T(x),\pi(j+1))$ and $f_nh(x,j)=(T(x),\pi(j)+1)$, so $\pi(j+1)=\pi(j)+1$ for all $j$, and $\pi$ is the translation by $c=\pi(0)$. Thus $h=r_c$. The count of $[f_n,g]$ is Theorem~\ref{prop:finite-subgroup}.
\end{proof}

\begin{remark}
The argument shows a little more. If $T$ is replaced by any rigid piecewise monotone chaotic map $u$ of $\I$ with $u(0)=0$ and $C(u^{n})=\{\id\}$, the same conclusion holds; and if the arms are indexed by a finite set $A$ with $|A|\ge3$ and $f(x,a)=(T(x),\pi(a))$ for a permutation $\pi$ of $A$, then $f$ is chaotic exactly when $\pi$ is a single cycle, in which case the centraliser is again cyclic. Thus the $n$-ods realise exactly the cyclic groups, and more complicated finite graphs would be needed to realise other finite groups as centralisers of chaotic maps; we do not pursue this. Note the contrast with the interval, where Theorem~\ref{thm:interval-count} forbids every finite value above $2$, and with the circle, where Theorem~\ref{thm:circle-all-n} realises every value on one and the same space. We do not determine $N(X_n)$ completely.
\end{remark}

\begin{figure}[t]
\centering
\includegraphics[width=\textwidth]{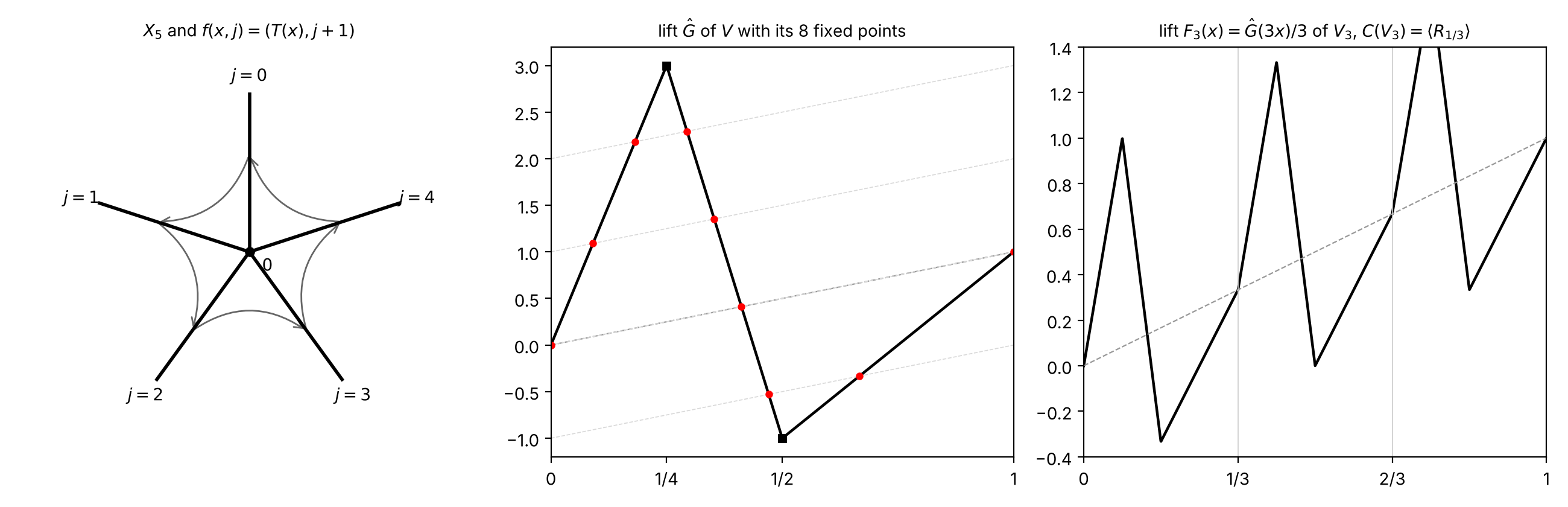}
\caption{Left: the $5$-od $X_5$ and the map $f_5(x,j)=(T(x),j+1)$, which has exactly five symmetries, the rotations of the arms. Middle: the lift $\hat G$ of the rigid degree-one circle map $V$ with its eight fixed points (dots) and its turning points (squares); the arc $[0,1/4]$ contains three fixed points and the arc $[1/2,1]$ only two, which rules out a reversing symmetry. Right: the lift $F_3(x)=\hat G(3x)/3$ of $V_3$, whose centraliser is the group of rotations by thirds, so that $|[V_3,g]|=3$ for every conjugate $g$ of $V_3$.}
\label{fig:prescribed}
\end{figure}

The definitions of $[f,g]$, $C(f)$ and Devaney chaos make sense on any metric space, and Proposition~\ref{prop:finite-subgroup} needs no compactness. For the real line this gives the same restriction as for the interval.

\begin{proposition}\label{prop:real-line}
For all continuous $f,g\colon\R\to\R$, $|[f,g]|\in\{0,1,2,\infty\}$. The value $\infty$ is attained by a Devaney chaotic map of $\R$: the piecewise linear map $F$ with $F(k)=k$, $F(k+1/3)=k+2$, $F(k+2/3)=k-1$ for all $k\in\Z$ is in $\CH(\R)$ and commutes with all integer translations.
\end{proposition}

\begin{proof}
The first assertion is Proposition~\ref{prop:finite-subgroup} with Lemma~\ref{lem:finite-order}. The map $F$ is continuous, satisfies $F(x+1)=F(x)+1$ by construction, so commutes with the translations $x\mapsto x+k$, and has slopes $6$, $-9$, $6$ on the laps $[k,k+1/3]$, $[k+1/3,k+2/3]$, $[k+2/3,k+1]$, with $F([k,k+1])=[k-1,k+2]$. Let $J$ be a nondegenerate bounded interval. As long as $F^{i}(J)$ contains no turning point in its interior, $F$ is affine on it and $|F^{i+1}(J)|\ge6|F^{i}(J)|$; if $F^{i}(J)$ contains exactly one turning point in its interior, the longer of the two pieces has length at least $|F^{i}(J)|/2$ and its image has length at least $3|F^{i}(J)|$. So the lengths grow geometrically until some $F^{i}(J)$ contains two turning points, hence a lap $[k+1/3,k+2/3]$, and then $F^{i+1}(J)\supseteq[k-1,k+2]$. By induction $F^{i+m}(J)\supseteq[k-1-m,k+2+m]$, because $F([a,a+1])=[a-1,a+2]$ for every integer $a$. Hence every bounded interval $J$ eventually covers every bounded interval, so $F$ is transitive; and $F^{N}(J)\supseteq J$ for large $N$ gives a fixed point of $F^{N}$ in $J$ by the intermediate value theorem (as in the proof of Lemma~\ref{lem:lift-chaotic}), so periodic points are dense. Thus $F\in\CH(\R)$ with $C(F)\supseteq\{x\mapsto x+k:k\in\Z\}$ infinite, and $|[F,F]|=\infty$.
\end{proof}

Whether the values $1$ and $2$ occur on $\R$, that is, whether $\R$ carries rigid chaotic maps or chaotic maps with exactly one reversing symmetry, is not discussed in this paper. It rely on compactness for the openness and closedness arguments but not for Proposition~\ref{prop:finite-subgroup}.

For homeomorphisms the situation on non-compact spaces is the same as on compact ones: finitely many conjugacies never occur. The proof of Lemma~\ref{lem:homeo-infinite} used compactness only to produce a transitive point and this is available on every complete separable metric space without isolated points.

\begin{proposition}\label{prop:homeo-noncompact}
Let $X$ be a complete separable metric space without isolated points and let $f\in\CH(X)$ be a homeomorphism. Then $f^{n}\neq f^{m}$ for $n\neq m$ and the powers of $f$ form an infinite cyclic subgroup of $C(f)$. For every conjugate $g$ of $f$ the set $[f,g]$ is infinite. In particular on $\R^{m}$ for $m\ge1$ and on every separable Banach space the number of conjugacies between two chaotic homeomorphisms is $0$ or infinite.
\end{proposition}

\begin{proof}
Let $U_1,U_2,\dots$ be a countable base of the topology of $X$. The set $\bigcup_{n\ge0}f^{-n}(U_i)$ is open and it is dense because $f$ is transitive: every nonempty open $V$ has some $f^{n}(V)\cap U_i\neq\emptyset$. By Proposition~\ref{fact:baire} the intersection over $i$ is dense and every point $x$ of it visits every $U_i$ so its orbit is dense. If $f^{n}=\id$ for some $n\ge1$ then the orbit of $x$ has at most $n$ points and a finite set is not dense since $X$ has no isolated points and infinitely many points. Hence $f^{n}\neq\id$ for $n\ge1$ and $f^{n}=f^{m}$ with $n>m$ would give $f^{n-m}=\id$. The powers of $f$ commute with $f$ and $[f,g]=h_0C(f)$ by Proposition~\ref{prop:finite-subgroup} whose proof does not use compactness. Euclidean spaces and separable Banach spaces are complete and separable and have no isolated points.
\end{proof}

\begin{example}\label{ex:plane}
We give a chaotic homeomorphism of the plane and ten explicit conjugacies to one of its conjugates. Let $A=\begin{pmatrix}2&1\\1&1\end{pmatrix}$ and $M=\begin{pmatrix}1&1\\1&0\end{pmatrix}$ so that $M^{2}=A$ and both matrices act on the torus $\T^{2}=\R^{2}/\Z^{2}$ and commute with the involution $z\mapsto-z$. Let $\wp$ be the Weierstrass function of the lattice $\Z+i\Z$. The map $\varphi(z)=\wp(z)$ induces a homeomorphism of the quotient $\T^{2}/\{\pm1\}$ onto the Riemann sphere $\widehat{\C}$ with $\varphi(0)=\infty$ because $\wp(z)=\wp(w)$ holds exactly when $w\equiv\pm z$ modulo the lattice. Since $A$ and $M$ fix $0$ and commute with $-1$ the formulas
\[
f(\varphi(z))=\varphi(Az)\qquad\text{and}\qquad G(\varphi(z))=\varphi(Mz)
\]
define homeomorphisms of $\widehat{\C}$ fixing $\infty$ and hence homeomorphisms $f$ and $G$ of $\C=\R^{2}$ with $G^{2}=f$ and $Gf=fG$. The map $f$ is Devaney chaotic. The periodic points of $A$ are the rational points of $\T^{2}$ which are dense and $\varphi$ maps them onto a dense set of periodic points of $f$ in $\C$. The map $A$ is transitive and a point with dense $A$-orbit is not periodic so its orbit avoids $0$ and $\varphi$ maps it onto a dense $f$-orbit in $\C$. By Proposition~\ref{prop:homeo-noncompact} the powers $G^{n}$ are pairwise distinct and all lie in $C(f)$. Now let $h$ be any homeomorphism of the plane for instance $h(x,y)=(x^{3},y+x^{2})$ and let $g=hfh^{-1}$ which is again chaotic. Then $[f,g]=hC(f)$ contains the ten pairwise distinct homeomorphisms
\[
h_k=h\circ G^{k}\qquad(k=0,1,\dots,9)
\]
that is $h$ and $hG$ and $hf$ and $hGf$ and $hf^{2}$ and $hGf^{2}$ and $hf^{3}$ and $hGf^{3}$ and $hf^{4}$ and $hGf^{4}$. Indeed $h_kf=hG^{k}f=hfG^{k}=ghG^{k}=gh_k$. In coordinates $h_k=h\circ\varphi\circ M^{k}\circ\varphi^{-1}$ where $M^{k}$ has the Fibonacci numbers $F_{k+1}$ and $F_k$ and $F_k$ and $F_{k-1}$ as entries. The negative powers give infinitely many more conjugacies. The set $[f,g]$ is countably infinite. The automorphism $A$ is expansive on $\T^{2}$ so its centraliser is countable and discrete by the argument of Lemma~\ref{lem:expansive-countable}. In fact it consists of the linear maps $\pm M^{n}$. A homeomorphism $u$ commuting with $A$ induces an integer matrix $B$ commuting with $A$ and the matrices commuting with $A$ in $\mathrm{GL}_2(\Z)$ are the $\pm M^{n}$ because they correspond to the units of $\Z[(1+\sqrt5)/2]$. By Proposition~\ref{fact:franks} the map $u$ is $B$ followed by a translation by a fixed point of $A$ and since $u$ and $B$ both fix $0$ we get $u=B=\pm M^{n}$. These maps descend to the maps $G^{n}$ on the sphere and a symmetry of $f$ on $\C$ extends to the sphere fixing $\infty$ and lifts to $\T^{2}$ so $C(f)=\{G^{n}:n\in\Z\}$ and $|[f,g]|=\aleph_0$. Together with Proposition~\ref{prop:homeo-noncompact} this shows that for chaotic homeomorphisms of the plane the only possible numbers of conjugacies are $0$ and $\aleph_0$ and $2^{\aleph_0}$ and that $\aleph_0$ occurs. Whether $2^{\aleph_0}$ occurs is open. By Lemma~\ref{lem:free} a continuum of symmetries would have to move every transitive point so it cannot come from homeomorphisms supported in a small disc.
\end{example}

\begin{remark}
The example also illustrates Proposition~\ref{prop:union-all} of Section~\ref{sec:topology} in a case where the sets $[f,g]$ are infinite. Every homeomorphism $h$ of the plane lies in exactly one set $[f,g]$ namely the one with $g=hfh^{-1}$ and that set is the countable discrete set $hC(f)=\{hG^{n}:n\in\Z\}$. Two homeomorphisms $h$ and $h'$ conjugate $f$ to the same map exactly when $h^{-1}h'$ is a power of $G$. The uniqueness of the conjugacy between the tent map and the logistic map is the same phenomenon with $C(T)$ trivial: there the set $[T,g]$ containing a given $h$ is the single point $\{h\}$.
\end{remark}

\begin{remark}
For the plane and for higher-dimensional Euclidean spaces Proposition~\ref{prop:finite-subgroup} gives no restriction: $\HX(\R^{m})$ contains rotations of every finite order for $m\ge2$, so every natural number is the order of a finite subgroup. The same holds for the space $C(\I)$ of real-valued continuous functions on $\I$ with the supremum metric, the space of signals: by Proposition~\ref{fact:kadec} every separable infinite-dimensional Banach space is homeomorphic to $\ell^{2}$, and $\ell^{2}\cong(\ell^{2})^{n}$ carries the cyclic permutation of the $n$ factors, a homeomorphism of order $n$. On these spaces the question whether every natural number is the number of conjugacies between two chaotic maps therefore reduces to the construction of chaotic maps with prescribed finite centralisers, as on the circle and the $n$-od. The lifting method of Lemma~\ref{lem:lift-centraliser} suggests how to proceed on a space with a free action of $\Z_n$ whose quotient carries a rigid chaotic map, but the chaos of the lifted map and the rigidity of the quotient map have to be established in each case, and we leave this for non-compact spaces open. For compact spaces the results of this series can be summarised as follows: $N(\I)\subseteq\{0,1,2,\infty\}$ with $0,1,2$ attained; $N(\Sone)\supseteq\{0,1,2,\dots\}$; $n\in N(X_n)$ for the $n$-od; and $N(\Sigma_2)\ni0,\aleph_0$ while $N(\Sigma_2^{+})\ni0,2$ for the full shifts.
\end{remark}

\section{The circle}\label{sec:circle}
We identify $\Sone$ with $\R/\Z$ and write $p(x)=kx$ for the $k$-fold covering. By Proposition~\ref{prop:gcd} and Lemma~\ref{lem:reversing-circle} and Proposition~\ref{prop:coverings} the finite centralisers of piecewise monotone chaotic circle maps and of chaotic coverings are cyclic or dihedral. The dihedral groups $D_{|d-1|}$ are realised by the coverings $E_d$. In this section we realise every cyclic group and every dihedral group in every degree in which Proposition~\ref{prop:gcd} allows them and we show that nothing else occurs.

\begin{lemma}\label{lem:lift-chaotic}
Let $\bar g$ be a piecewise monotone circle map of degree $\bar d$ with a lift $\bar G$ such that $\bar G(0)=0$ and $\bar G$ maps every turning point into $\Z$ and $|\bar G(x)-\bar G(y)|\ge\lambda|x-y|$ for $x$ and $y$ in the same lap with $\lambda>1$. Assume that $|\bar d|\ge2$ or that $\bar d=1$ and $\bar G([0,1])\supseteq[c,c+2]$ for some integer $c$. Let $k\ge1$ with $\bar d\equiv1\pmod k$ and let $f$ be the circle map with lift $F(x)=\bar G(kx)/k$. Then $f$ is a piecewise monotone circle map of degree $\bar d$ with $k$ times as many turning points as $\bar g$. It commutes with $R_{1/k}$ and satisfies $p\circ f=\bar g\circ p$. It is locally eventually onto and Devaney chaotic.
\end{lemma}

\begin{proof}
$F(x+1)=\bar G(kx+k)/k=F(x)+\bar d$ and so $f$ has degree $\bar d$. $F(x+1/k)=\bar G(kx+1)/k=F(x)+\bar d/k$ and $\bar d/k\equiv1/k\pmod1$ because $\bar d\equiv1\pmod k$. So $f$ commutes with $R_{1/k}$. The turning points of $F$ in $[0,1)$ are the points $(t+j)/k$ with $t$ a turning point of $\bar G$ in $[0,1)$ and $0\le j<k$. Finally $p(f(x))=kF(x)=\bar G(kx)=\bar g(p(x))$ modulo $1$.

$F$ maps $\tfrac1k\Z$ into itself because $F(j/k)=\bar G(j)/k=j\bar d/k$ as $\bar G$ has degree $\bar d$ and $\bar G(0)=0$. $F$ maps its turning points into $\tfrac1k\Z$ because $\bar G$ maps its turning points into $\Z$. On each lap $F$ expands distances by at least $\lambda$. Let $P$ be a lap of $F^{n}$. Its end points are turning points of $F^{n}$. Each of them is mapped by some $F^{j}$ with $j<n$ to a turning point of $F$ and then by $F^{n-j}$ into $\tfrac1k\Z$. So $F^{n}(P)$ is an interval with end points in $\tfrac1k\Z$ which are distinct because $F^{n}$ is strictly monotone on $P$. Hence $|F^{n}(P)|\ge1/k$. On the other hand $F^{n-1}(P)$ lies in a lap of $F$ and so $|F^{n}(P)|\le A$ for a constant $A$ independent of $n$. The expansion gives $|P|\le A\lambda^{-n}$. Consequently every arc $J$ contains a lap $P$ of $F^{n}$ for $n$ large and then $F^{n}(J)\supseteq[j/k,(j+1)/k]$ for some integer $j$.

We claim that $\bar G^{m}([0,1])$ contains an interval with integer end points of length at least $m+1$ for every $m\ge1$. First let $|\bar d|\ge2$. Since $\bar G(a)=a\bar d$ for every integer $a$ the image $\bar G([a,a+1])$ contains the interval between $a\bar d$ and $(a+1)\bar d$ which has integer end points and length $|\bar d|\ge2$. If $\bar G^{m}([0,1])\supseteq[b,b+L]$ with integers $b$ and $L\ge m+1$ then $\bar G^{m+1}([0,1])\supseteq\bigcup_{i=0}^{L-1}\bar G([b+i,b+i+1])$ which contains the interval between $b\bar d$ and $(b+L)\bar d$ of length $L|\bar d|\ge2L\ge L+1\ge m+2$. Now let $\bar d=1$. Then $\bar G(y+j)=\bar G(y)+j$ for integers $j$. If $\bar G^{m}([0,1])\supseteq[b,b+L]$ with $L\ge m+1$ then $\bar G^{m+1}([0,1])\supseteq\bigcup_{i=0}^{L-1}(\bar G([0,1])+b+i)\supseteq\bigcup_{i=0}^{L-1}[c+b+i,c+b+i+2]=[c+b,c+b+L+1]$ of length $L+1\ge m+2$. The base case $m=1$ holds in both cases. This proves the claim.

Since $\bar G(y+j)=\bar G(y)+j\bar d$ for integers $j$ we get by induction $\bar G^{m}(y+j)=\bar G^{m}(y)+j\bar d^{m}$. Hence $F^{m}([j/k,(j+1)/k])=\tfrac1k\bar G^{m}([j,j+1])=\tfrac1k(\bar G^{m}([0,1])+j\bar d^{m})$ and this contains an interval of length at least $(m+1)/k$. For $m\ge k$ this length is at least $1$ and so $f^{n+m}(J)=\Sone$. Thus $f$ is locally eventually onto and in particular transitive.

For dense periodic points let $J$ be an arc lifted to an interval $\tilde J$ of length less than $1$ and let $P=[p,q]\subseteq\tilde J$ be a lap of $F^{n}$ as above. By the previous paragraph $F^{N}(P)$ contains an interval of length more than $2$ for $N=n+m$ with $m$ large and hence contains $P+c'$ for some integer $c'$. The continuous function $x\mapsto F^{N}(x)-x-c'$ on $P$ is at most $p+c'-x-c'\le0$ at a point $x$ where $F^{N}$ attains a value $\le p+c'$ and at least $q+c'-x-c'\ge0$ at a point where it attains a value $\ge q+c'$. By the intermediate value theorem it vanishes at some $x\in P$ and $x$ projects to a periodic point of $f$ in $J$.
\end{proof}

\begin{lemma}\label{lem:lift-centraliser}
Let $\bar g$ and $f$ be as in Lemma~\ref{lem:lift-chaotic} and assume that $\bar g$ is chaotic and has turning points. Then $\langle R_{1/k}\rangle\le C^{+}(f)$ and $C^{+}(f)$ is cyclic. Every $h\in C(f)$ descends to a homeomorphism $\bar h$ of $\Sone$ with $p\circ h=\bar h\circ p$ and $\bar h\in C(\bar g)$. If $C(\bar g)=\{\id\}$ then $C(f)=\langle R_{1/k}\rangle$ which is cyclic of order $k$. If $C(\bar g)=\{\id,\kappa\}$ and $\bar G$ is odd then $C(f)=\langle R_{1/k},\kappa\rangle$ which is dihedral of order $2k$.
\end{lemma}

\begin{proof}
$R_{1/k}\in C^{+}(f)$ by Lemma~\ref{lem:lift-chaotic} and $C^{+}(f)$ is cyclic by Proposition~\ref{prop:gcd} since $f$ is chaotic and piecewise monotone with turning points. Let $h\in C(f)$. The subgroup $C^{+}(f)$ has index at most $2$ in $C(f)$ and so it is normal. Hence $hC^{+}(f)h^{-1}=C^{+}(f)$ and $h\langle R_{1/k}\rangle h^{-1}$ is a subgroup of order $k$ of the cyclic group $C^{+}(f)$. A cyclic group has only one subgroup of each order. So $h\langle R_{1/k}\rangle h^{-1}=\langle R_{1/k}\rangle$ and $h$ maps every orbit of $\langle R_{1/k}\rangle$ onto an orbit of $\langle R_{1/k}\rangle$. These orbits are the fibres of $p$. So there is a bijection $\bar h$ of $\Sone$ with $p\circ h=\bar h\circ p$. It is continuous because $p$ is a quotient map and its inverse is continuous for the same reason applied to $h^{-1}$. So $\bar h\in\HX(\Sone)$. From $p\circ f=\bar g\circ p$ we get
\[
p\circ h\circ f=\bar h\circ p\circ f=\bar h\circ\bar g\circ p,\qquad p\circ f\circ h=\bar g\circ p\circ h=\bar g\circ\bar h\circ p .
\]
Since $hf=fh$ and $p$ is surjective this gives $\bar h\bar g=\bar g\bar h$ and so $\bar h\in C(\bar g)$.

If $\bar h=\id$ then $p\circ h=p$ and so $h(x)-x\in\tfrac1k\Z$ for every $x$. By continuity and connectedness of $\Sone$ the difference $h(x)-x$ is a constant $j/k$ and $h=R_{j/k}$. So if $C(\bar g)=\{\id\}$ then $C(f)=\langle R_{1/k}\rangle$. If $C(\bar g)=\{\id,\kappa\}$ and $\bar G$ is odd then $F(-x)=\bar G(-kx)/k=-F(x)$ and so $\kappa\in C(f)$. Let $h\in C(f)$. If $\bar h=\id$ then $h\in\langle R_{1/k}\rangle$ as before. If $\bar h=\kappa$ then $\kappa h\in C(f)$ descends to $\kappa\bar h=\id$ because $p\circ\kappa=\kappa\circ p$. So $\kappa h\in\langle R_{1/k}\rangle$ and $h\in\kappa\langle R_{1/k}\rangle$. Hence $C(f)=\langle R_{1/k},\kappa\rangle$. This group is dihedral of order $2k$ because $\kappa R_{1/k}\kappa=R_{-1/k}$ and $\kappa\notin\langle R_{1/k}\rangle$.
\end{proof}

\begin{figure}[t]
\centering
\includegraphics[width=\textwidth]{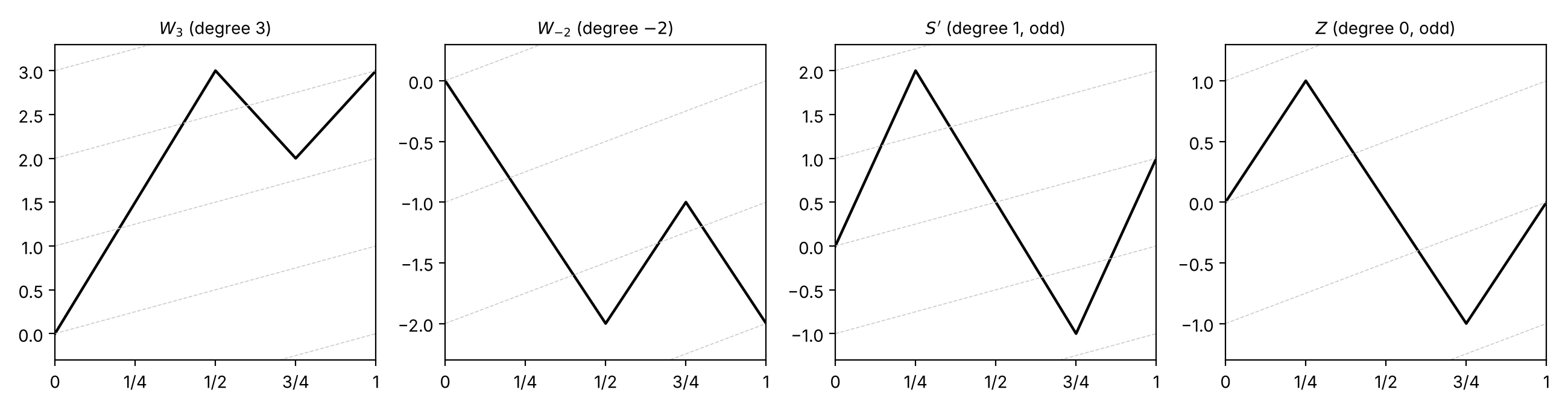}
\caption{Lifts on $[0,1]$ of four base maps. $W_3$ and $W_{-2}$ are rigid. $S'$ and $Z$ have odd lifts and their only nontrivial symmetry is $\kappa$. The $k$-fold lifts of these maps realise the cyclic and the dihedral groups in degrees $3$ and $-2$ and $1$ and $0$.}
\label{fig:base}
\end{figure}

We now construct in every degree $d$ a rigid chaotic circle map and a chaotic circle map whose only nontrivial symmetry is $\kappa$. All base maps are piecewise linear with one local maximum and one local minimum. Figures~\ref{fig:prescribed} and~\ref{fig:base} show their lifts.

Let $\hat G\colon\R\to\R$ be the piecewise linear map with
\[
\hat G(0)=0,\qquad \hat G(1/4)=3,\qquad \hat G(1/2)=-1,\qquad \hat G(1)=1,
\]
extended by $\hat G(x+1)=\hat G(x)+1$ and let $V$ be the circle map with lift $\hat G$ (Figure~\ref{fig:prescribed}). Thus $V$ has degree $1$ and one local maximum at $1/4$ and one local minimum at $1/2$ and $\hat G$ has slopes $12$ and $-16$ and $4$ on its three laps. For $n\ge1$ let $V_n$ be the circle map with lift $F_n(x)=\hat G(nx)/n$.

\begin{lemma}\label{lem:V-chaotic}
$V\in\CH(\Sone)$, and $V$ is locally eventually onto.
\end{lemma}

\begin{proof}
$\hat G(0)=0$, the turning points $1/4$ and $1/2$ are mapped to the integers $3$ and $-1$, and the slopes have absolute value at least $4$. Lemma~\ref{lem:markov} applies.
\end{proof}

\begin{lemma}\label{lem:V-fixed}
$V$ has exactly eight fixed points, namely $0$, $1/11$, $2/11$, $5/17$, $6/17$, $7/17$, $8/17$ and $2/3$. The fibre $V^{-1}(0)$ contains both turning points, and no other fixed point has a turning point in its fibre.
\end{lemma}

\begin{proof}
The fixed points of $V$ are the solutions in $[0,1)$ of $\hat G(x)=x+j$ with $j\in\Z$. On $[0,1/4]$ we have $\hat G(x)=12x$, and $12x=x+j$ gives $x=j/11$, which lies in $[0,1/4]$ for $j=0,1,2$. On $[1/4,1/2]$ we have $\hat G(x)=7-16x$, and $7-16x=x+j$ gives $x=(7-j)/17$, which lies in $[1/4,1/2]$ exactly for $j\in\{-1,0,1,2\}$, giving $8/17$, $7/17$, $6/17$ and $5/17$. On $[1/2,1]$ we have $\hat G(x)=4x-3$, and $4x-3=x+j$ gives $x=(3+j)/3$, which lies in $[1/2,1]$ for $j=-1$ and $j=0$, giving $2/3$ and $1\equiv0$. Since $\hat G(1/4)=3$ and $\hat G(1/2)=-1$ are integers, both turning points lie in $V^{-1}(0)$, and they lie in no other fibre.
\end{proof}

\begin{lemma}\label{lem:V-rigid}
$V$ is rigid.
\end{lemma}

\begin{proof}
$V$ is piecewise monotone of degree $1$ with $m=1$ local maximum, so by Theorem~\ref{prop:gcd} the order of $C^{+}(V)$ divides $\gcd(1,0)=1$, and $C^{+}(V)$ is trivial. Suppose $r\in C(V)$ reverses orientation. By Lemma~\ref{lem:sym-type} $r$ maps local maxima of $V$ to local minima and vice versa, so $r(1/4)=1/2$ and $r(1/2)=1/4$. Also $r$ permutes $\operatorname{Fix}(V)$ and maps $V^{-1}(x)$ onto $V^{-1}(r(x))$; since $V^{-1}(0)$ is the only fibre over a fixed point containing a turning point (Lemma~\ref{lem:V-fixed}), $r(0)=0$. Now $r$ is an orientation-reversing homeomorphism fixing $0$ and sending $1/4$ to $1/2$, so it maps the closed arc $[0,1/4]$ onto the closed arc traversed from $0$ in the negative direction to $1/2$, which is $[1/2,1]$. But $[0,1/4]$ contains the three fixed points $0$, $1/11$ and $2/11$, while $[1/2,1]$ contains only the two fixed points $2/3$ and $1\equiv0$, and $r$ maps fixed points bijectively to fixed points. This contradiction shows that $C(V)=\{\id\}$.
\end{proof}

\begin{lemma}\label{lem:W-rigid}
For $d\ge2$ let $W_d$ be the circle map with the piecewise linear lift through $(0,0)$ and $(1/2,d)$ and $(3/4,d-1)$ and $(1,d)$. For $d\le-2$ let $W_d$ be the circle map with the piecewise linear lift through $(0,0)$ and $(1/2,d)$ and $(3/4,d+1)$ and $(1,d)$. Then $W_d$ is a chaotic piecewise monotone map of degree $d$ with one local maximum and one local minimum and $W_d$ is rigid.
\end{lemma}

\begin{proof}
Let $F$ be the lift. In both cases $F(0)=0$ and the turning points $1/2$ and $3/4$ are mapped to integers and the slopes are $2d$ and $\mp4$ and $\pm4$ which have absolute value at least $4$. By Lemma~\ref{lem:markov} the map $W_d$ is chaotic. It has one local maximum and one local minimum. By Proposition~\ref{prop:gcd} the group $C^{+}(W_d)$ has order dividing $\gcd(1,d-1)=1$ and so it is trivial. Suppose $r\in C(W_d)$ reverses orientation. The fixed points of $W_d$ are the solutions in $[0,1)$ of $F(x)=x+j$ with $j\in\Z$.

First let $d\ge2$. On $[0,1/2]$ we have $F(x)=2dx$ and $2dx=x+j$ gives $x=j/(2d-1)$ which lies in $[0,1/2]$ for $j=0,\dots,d-1$. On $[1/2,3/4]$ we have $F(x)=d+2-4x$ and $d+2-4x=x+j$ gives $x=(d+2-j)/5$ which lies in $[1/2,3/4]$ only for $j=d-1$ and $x=3/5$. On $[3/4,1]$ we have $F(x)=4x+d-4$ and $4x+d-4=x+j$ gives $x=(4+j-d)/3$ which lies in $[3/4,1]$ only for $j=d-1$ and $x=1\equiv0$. So $\operatorname{Fix}(W_d)$ consists of the $d$ points $j/(2d-1)$ with $0\le j\le d-1$ and the point $3/5$. The fibre $W_d^{-1}(0)$ contains both turning points because $F(1/2)=d$ and $F(3/4)=d-1$ are integers and no other fixed point has a turning point in its fibre. Since $r$ maps turning points to turning points and fibres over fixed points to fibres over fixed points we get $r(0)=0$. By Lemma~\ref{lem:sym-type} $r$ maps the local maximum $1/2$ to the local minimum $3/4$. An orientation-reversing homeomorphism fixing $0$ and mapping $1/2$ to $3/4$ maps the closed arc $[0,1/2]$ onto the closed arc traversed from $0$ in the negative direction to $3/4$ which is $[3/4,1]$. The arc $[0,1/2]$ contains the $d\ge2$ fixed points $j/(2d-1)$ with $0\le j\le d-1$ because $(d-1)/(2d-1)<1/2$. The arc $[3/4,1]$ contains only the fixed point $1\equiv0$ because $3/5<3/4$. As $r$ maps fixed points bijectively to fixed points this is a contradiction.

Now let $d\le-2$. On $[0,1/2]$ we have $F(x)=2dx$ and $x=j/(2d-1)$ lies in $[0,1/2]$ exactly for $d\le j\le0$ which gives $|d|+1$ fixed points. On $[1/2,3/4]$ we have $F(x)=4x+d-2$ and $4x+d-2=x+j$ gives $x=(j+2-d)/3$ which lies in $[1/2,3/4]$ only for $j=d$ and $x=2/3$. On $[3/4,1]$ we have $F(x)=d+4-4x$ and $d+4-4x=x+j$ gives $x=(d+4-j)/5$ which lies in $[3/4,1]$ only for $j=d$ with $x=4/5$ and $j=d-1$ with $x=1\equiv0$. Here $1/2$ is a local minimum and $3/4$ is a local maximum. The fibre of $0$ contains both turning points and no other fixed point has a turning point in its fibre. So $r(0)=0$ and $r(1/2)=3/4$ by Lemma~\ref{lem:sym-type} and $r$ maps $[0,1/2]$ onto $[3/4,1]$. The arc $[0,1/2]$ contains $|d|+1\ge3$ fixed points and the arc $[3/4,1]$ contains only the two fixed points $4/5$ and $1\equiv0$. This is a contradiction. Hence $C(W_d)=\{\id\}$ in both cases.
\end{proof}

\begin{lemma}\label{lem:W0}
Let $W_0$ be the circle map of degree $0$ with the piecewise linear lift through $(0,0)$ and $(1/2,2)$ and $(3/4,-1)$ and $(1,0)$. Then $W_0$ is chaotic and rigid.
\end{lemma}

\begin{proof}
The lift $F$ satisfies $F(0)=0$ and maps the turning points $1/2$ and $3/4$ to the integers $2$ and $-1$ and has slopes $4$ and $-12$ and $4$ and $F([0,1])=[-1,2]\supseteq[-1,1]$. By Lemma~\ref{lem:markov} the map $W_0$ is chaotic. It has one local maximum so $C^{+}(W_0)$ is trivial by Proposition~\ref{prop:gcd}. The fixed points are the solutions of $F(x)=x+j$. On $[0,1/2]$ we have $4x=x+j$ with solutions $0$ and $1/3$. On $[1/2,3/4]$ we have $8-12x=x+j$ with solutions $(8-j)/13$ for $j\in\{-1,0,1\}$. On $[3/4,1]$ we have $4x-4=x+j$ with the only solution $1\equiv0$. The fibre of $0$ contains both turning points and no other fixed point has a turning point in its fibre. A reversing symmetry $r$ would fix $0$ and map $1/2$ to $3/4$ by Lemma~\ref{lem:sym-type} and hence map the arc $[0,1/2]$ which contains the two fixed points $0$ and $1/3$ onto the arc $[3/4,1]$ which contains only the fixed point $0$. This is impossible and $W_0$ is rigid.
\end{proof}

\begin{lemma}\label{lem:odd-base}
Let $F_S$ be the lift of the odd sawtooth with $F_S(x)=3x$ on $[0,1/3]$ and $2-3x$ on $[1/3,2/3]$ and $3x-2$ on $[2/3,1]$ extended by $F_S(x+1)=F_S(x)+1$. For $|d|\ge2$ let $S_d$ be the circle map with lift $dF_S$. Let $S'$ be the circle map with the piecewise linear lift through $(0,0)$ and $(1/4,2)$ and $(1/2,1/2)$ and $(3/4,-1)$ and $(1,1)$ extended with degree $1$. Let $Z$ be the circle map with the piecewise linear lift through $(0,0)$ and $(1/4,1)$ and $(1/2,0)$ and $(3/4,-1)$ and $(1,0)$ extended with degree $0$. Then $S_d$ has degree $d$ and $S'$ has degree $1$ and $Z$ has degree $0$. All three lifts are odd functions. All three maps are chaotic piecewise monotone maps with one local maximum and one local minimum and their centralisers are $\{\id,\kappa\}$. Moreover $S'$ satisfies $\hat S'([0,1])=[-1,2]$ for its lift $\hat S'$.
\end{lemma}

\begin{proof}
$F_S$ is odd because $F_S(-x)=F_S(1-x)-1$ and the graph on $[0,1]$ is symmetric under the point reflection through $(1/2,1/2)$. Hence $dF_S$ is odd. For $S'$ the lift satisfies $\hat S'(1-x)=1-\hat S'(x)$ on $[0,1]$ by inspection of the five points and the slopes $8$ and $-6$ and $-6$ and $8$ and so $\hat S'(-x)=\hat S'(1-x)-1=-\hat S'(x)$. For $Z$ the lift satisfies $\hat Z(1-x)=-\hat Z(x)$ on $[0,1]$ and degree $0$ and so it is odd. In all three cases the lift vanishes at $0$ and maps the turning points to integers and has slopes of absolute value at least $3$. By Lemma~\ref{lem:markov} the maps are chaotic. Each has one local maximum and one local minimum. By Proposition~\ref{prop:gcd} the group $C^{+}$ is trivial in each case since $\gcd(1,d-1)=1$ for every $d$. An odd lift means that the map commutes with $\kappa$. So $\kappa$ is a nontrivial symmetry and $C=\{\id,\kappa\}$ because $C^{+}$ has index at most $2$. Finally $\hat S'([0,1])=[-1,2]$ because the minimum $-1$ and the maximum $2$ are attained at the turning points.
\end{proof}

\begin{theorem}\label{thm:degree}
Let $d\neq1$ and let $f\in\CH(\Sone)$ be piecewise monotone of degree $d$ with turning points. Then $C(f)$ is cyclic of order $k$ or dihedral of order $2k$ for some divisor $k$ of $d-1$. If $f$ is a chaotic covering of degree $d$ then $C(f)$ is dihedral of order $2|d-1|$.
\end{theorem}

\begin{theorem}\label{thm:degree-realise}
Let $d\in\Z$ and let $k\ge1$ divide $d-1$ where every $k$ is allowed when $d=1$. There is a piecewise monotone chaotic circle map of degree $d$ with centraliser cyclic of order $k$ and another one with centraliser dihedral of order $2k$.
\end{theorem}

\begin{proof}[Proof of Theorem~\ref{thm:degree}]
Let $f$ be piecewise monotone with $m\ge1$ local maxima and $d\neq1$. By Proposition~\ref{prop:gcd} the group $C^{+}(f)$ is cyclic of order $k$ dividing $\gcd(m,d-1)$ and so $k\mid d-1$. Since $C^{+}(f)$ has index at most $2$ we get $|C(f)|\in\{k,2k\}$. If $|C(f)|=2k$ then $C(f)$ contains an orientation-reversing element and $C(f)$ is dihedral by Lemma~\ref{lem:reversing-circle}. Coverings are covered by Proposition~\ref{prop:coverings}.

\end{proof}

\begin{proof}[Proof of Theorem~\ref{thm:degree-realise}]
First let $d=0$. Then $k=1$ and the map $W_0$ of Lemma~\ref{lem:W0} is rigid while $Z$ of Lemma~\ref{lem:odd-base} has centraliser $\{\id,\kappa\}$ which is dihedral of order $2$. Next let $d=1$ and $k\ge1$. Let $V$ be the rigid chaotic map of degree $1$ of Lemma~\ref{lem:V-rigid} with lift $\hat G$ which satisfies $\hat G([0,1])=[-1,3]\supseteq[-1,1]$. The hypotheses of Lemma~\ref{lem:lift-chaotic} hold with $\bar d=1$ and $c=-1$ and every $k$ divides $\bar d-1=0$. By Lemmas~\ref{lem:lift-chaotic} and~\ref{lem:lift-centraliser} the lifted map $V_k$ with lift $\hat G(kx)/k$ is chaotic of degree $1$ with $C(V_k)=\langle R_{1/k}\rangle$ cyclic of order $k$. Likewise the map $S'$ of Lemma~\ref{lem:odd-base} has odd lift with $\hat S'([0,1])=[-1,2]\supseteq[-1,1]$ and centraliser $\{\id,\kappa\}$ and its $k$-fold lift has centraliser $\langle R_{1/k},\kappa\rangle$ dihedral of order $2k$. Finally let $|d|\ge2$ and $k\mid d-1$. The map $W_d$ of Lemma~\ref{lem:W-rigid} is rigid and chaotic of degree $d$ and its lift satisfies the hypotheses of Lemma~\ref{lem:lift-chaotic} with $|\bar d|\ge2$ and $\bar d\equiv1\pmod k$. Its $k$-fold lift has cyclic centraliser of order $k$. The map $S_d$ of Lemma~\ref{lem:odd-base} has odd lift and centraliser $\{\id,\kappa\}$ and its $k$-fold lift has dihedral centraliser of order $2k$.
\end{proof}

\begin{corollary}\label{cor:degree-count}
For piecewise monotone chaotic circle maps of degree $d\neq1$ the finite values of $|[f,g]|$ are exactly $0$ and the numbers $k$ and $2k$ with $k\mid d-1$. For degree $1$ they are exactly $0$ and all natural numbers. For chaotic coverings of degree $d$ the values are exactly $0$ and $2|d-1|$. Consequently $N(\Sone)$ contains $0$ and every natural number.
\end{corollary}

\begin{proof}
By Proposition~\ref{prop:finite-subgroup} the value $|[f,g]|$ is $0$ or $|C(f)|$ and the latter is attained for $g=f$. Theorems~\ref{thm:degree} and~\ref{thm:degree-realise} list the possible orders and realise them. The value $0$ occurs for non-conjugate maps of the same degree such as $W_d$ and the $k$-fold lift of $W_d$ for $k\ge2$ which have different numbers of turning points.
\end{proof}

\begin{theorem}\label{thm:circle-all-n}
For every $n\ge1$ the map $V_n$ with lift $\hat G(nx)/n$ is a chaotic circle map of degree $1$ with exactly $n$ symmetries. So $|[V_n,g]|=n$ for every $g\in[V_n]$.
\end{theorem}

\begin{proof}
This is the case $d=1$ and $k=n$ of the proof of Theorem~\ref{thm:degree-realise} together with Proposition~\ref{prop:finite-subgroup}.
\end{proof}

\begin{proposition}\label{prop:odd-count}
Let $f,g\in\CH(\Sone)$ be piecewise monotone or coverings and suppose $|[f,g]|=n$ with $n\ge3$ odd. Then $f$ has turning points and $C(f)$ is cyclic of order $n$ and $n$ divides the number $m$ of local maxima of $f$ and $n$ divides $d-1$ where $d$ is the degree. The map $f$ is conjugate to a map commuting with $R_{1/n}$ and that map descends through the $n$-fold covering $p$ to a chaotic map of degree $d$ with $m/n$ local maxima.
\end{proposition}

\begin{proof}
By Proposition~\ref{prop:finite-subgroup} $|C(f)|=n$. A covering has centraliser of even order by Proposition~\ref{prop:coverings}. So $f$ has turning points. By Proposition~\ref{prop:gcd} $|C^{+}(f)|$ divides $\gcd(m,d-1)$ and $|C(f)|\in\{|C^{+}(f)|,2|C^{+}(f)|\}$. Since $n$ is odd $C(f)=C^{+}(f)$ is cyclic of order $n$ and $n$ divides $m$ and $d-1$. By Proposition~\ref{prop:gcd} there is $u$ with $u^{-1}C(f)u=\langle R_{1/n}\rangle$ and then $u^{-1}fu$ commutes with $R_{1/n}$. The descent is the first part of Lemma~\ref{lem:lift-centraliser} read backwards: $u^{-1}fu$ commutes with $R_{1/n}$ and so maps fibres of $p$ to fibres of $p$ and induces a continuous map $\bar g$ with $p\circ u^{-1}fu=\bar g\circ p$ which is chaotic as a factor of a chaotic map and has degree $d$ and $m/n$ local maxima.
\end{proof}

\begin{proposition}\label{prop:two-ways}
Let $f\in\CH(\Sone)$ be piecewise monotone or a covering with $|C(f)|=2$. Then either $C(f)=\{\id,r\}$ with $r$ an orientation-reversing involution or $C(f)=\{\id,c\}$ with $c$ conjugate to the half-turn $R_{1/2}$. Both cases occur. In the first case the two conjugacies from $f$ to any conjugate $g$ have opposite orientations and in the second case they have the same orientation. The second case requires turning points and an even number of local maxima and an odd degree.
\end{proposition}

\begin{proof}
A group of order $2$ is generated by an involution. If it reverses orientation we are in the first case. If it preserves orientation it is conjugate to $R_{1/2}$ by Proposition~\ref{prop:gcd}. The first case occurs for the doubling map $E_2$ with $r=\kappa$ by Proposition~\ref{prop:coverings} and for the maps of Lemma~\ref{lem:odd-base}. The second case occurs for $V_2$ by Theorem~\ref{thm:circle-all-n}. The conjugacies from $f$ to $g$ are $h$ and $hr$ or $h$ and $hc$ by Proposition~\ref{prop:finite-subgroup} and composition with $r$ reverses orientation while composition with $c$ preserves it. In the second case $C^{+}(f)$ has order $2$ and by Proposition~\ref{prop:gcd} $2$ divides $\gcd(m,d-1)$ and $f$ is not a covering by Proposition~\ref{prop:coverings}.
\end{proof}

\begin{remark}
For odd $n$ the group $C(V_n)$ is cyclic and contains no reflection, in agreement with Theorem~\ref{prop:gcd}: a reversing symmetry would make $|C(V_n)|=2n$ even. The maps $V_n$ thus complement the coverings $E_d$, whose centralisers are dihedral of order $2|d-1|$: on the circle every finite cyclic group and every dihedral group is the centraliser of a chaotic map. By Proposition~\ref{prop:gcd} and Lemma~\ref{lem:reversing-circle} these are all the finite groups that can occur. The construction is the circle analogue of the $n$-od construction below, with the $n$-fold covering $p$ playing the role of the identification of the $n$ arms; the rigid base map $V$ is needed because a base map with a reflection produces the dihedral groups.
\end{remark}

\begin{example}
$V_1=V$ is rigid, so $|[V,g]|=1$ for all $g\simeq V$; $V_2$ has the half-turn $R_{1/2}$ as its only nontrivial symmetry, so $|[V_2,g]|=2$, but unlike $S$ and $E_2$ its symmetry preserves orientation; $V_3$ (Figure~\ref{fig:prescribed}) has exactly three symmetries, the rotations by thirds, and is the simplest chaotic circle map with an odd number of symmetries greater than one. All $V_n$ have degree $1$ while the lifts of $S_d$ and $W_d$ realising the same groups in degree $d$ have degree $d$.
\end{example}

\section{The sets of pairs with a prescribed number of conjugacies}\label{sec:sets}

For a metric space $X$ and $n\in\{0,1,2,\dots\}\cup\{\infty\}$ let
\[
[n]_X=\{(f,g)\in\CH(X)\times\CH(X): |[f,g]|=n\}
\]
where $\infty$ stands for any infinite cardinality. We equip $\CH(X)\times\CH(X)$ with the product of the uniform topologies. The sets $[n]_X$ partition $\CH(X)\times\CH(X)$ and $[n]_X\neq\emptyset$ exactly when $n\in N(X)$. Let $E_X=\{(f,g): g\in[f]\}$ be the conjugacy relation and $D_n=\{f\in\CH(X): |C(f)|=n\}$.

\begin{proposition}\label{prop:sets-basic}
Let $X$ be a compact metric space. Then $[0]_X$ is the complement of $E_X$ and for $n\ge1$
\[
[n]_X=\{(f,g)\in E_X: f\in D_n\}=\{(f,g)\in E_X: g\in D_n\}=\bigcup_{f\in D_n}\{f\}\times[f].
\]
Each $[n]_X$ is invariant under $(f,g)\mapsto(g,f)$ and under $(f,g)\mapsto(\psi f\psi^{-1},\varphi g\varphi^{-1})$ for all $\psi,\varphi\in\HX(X)$.
\end{proposition}

\begin{proof}
By Proposition~\ref{prop:finite-subgroup} $|[f,g]|=|C(f)|$ when $g\in[f]$ and $|[f,g]|=0$ otherwise. Conjugate maps have isomorphic centralisers by Proposition~\ref{prop:finite-subgroup} and so $f\in D_n$ if and only if $g\in D_n$ for $(f,g)\in E_X$. Inversion of conjugacies gives the first symmetry and $[\psi f\psi^{-1},\varphi g\varphi^{-1}]=\varphi[f,g]\psi^{-1}$ gives the second. \end{proof}

\begin{proposition}\label{prop:sets-descriptive}
Let $X$ be a compact metric space. All statements being relative to $\CH(X)^{2}$ the relation $E_X$ is the trace of an analytic subset of $C(X,X)^{2}$ and $[0]_X$ is the trace of a coanalytic set. For finite $n\ge1$ the set $[n]_X$ is the difference $A_n\setminus A_{n+1}$ of the traces $A_m=\{(f,g):|[f,g]|\ge m\}$ of analytic sets and $[\infty]_X=\bigcap_mA_m$.
\end{proposition}

\begin{proof}
The map $(f,\psi)\mapsto(f,\psi f\psi^{-1})$ is continuous because composition and inversion are continuous on compact spaces and $C(X,X)\times\HX(X)$ is a Polish space by Proposition~\ref{fact:dst}. A continuous image of a Polish space is analytic by Proposition~\ref{fact:dst}. The set $\tilde A_m$ of pairs in $C(X,X)^{2}$ with at least $m$ conjugacies is the projection to the first two coordinates of the set of tuples $(f,g,h_1,\dots,h_m)$ in $C(X,X)^{2}\times\HX(X)^{m}$ with $h_if=gh_i$ for all $i$ and $h_i\neq h_j$ for $i\neq j$. This set is the intersection of a closed set with an open set in a Polish space and so it is Borel and its projection is analytic by Proposition~\ref{fact:dst} and $A_m$ is its trace on $\CH(X)^{2}$. The complement of $E_X=A_1$ is coanalytic in the same relative sense.
\end{proof}

\begin{proposition}\label{prop:sets-general}
Let $X$ be a compact metric space. The set $[0]_X$ is dense in $\CH(X)\times\CH(X)$ if and only if no conjugacy class has nonempty interior in $\CH(X)$. If $[n]_X$ is dense for some $n\ge1$ then $D_n$ is dense in $\CH(X)$ and $E_X$ is dense in $\CH(X)\times\CH(X)$.
\end{proposition}

\begin{proof}
Suppose $[0]_X$ is not dense. Then there are nonempty open sets $U,V\subseteq\CH(X)$ with $U\times V\subseteq E_X$. Fix $f\in U$. Every $g\in V$ is conjugate to $f$ and every $u\in U$ is conjugate to every $g\in V$ and hence to $f$. So $U\subseteq[f]$ and $[f]$ has nonempty interior. Conversely if $U\subseteq[f]$ is nonempty and open then $U\times U\subseteq E_X$ misses $[0]_X$. The projection of a dense set is dense and the projection of $[n]_X$ to the first factor is $D_n$ by Proposition~\ref{prop:sets-basic} and $[n]_X\subseteq E_X$. \end{proof}

\begin{proposition}\label{prop:sets-products}
Let $f,g$ be conjugate topologically mixing maps in $\CH(X)$ and $f',g'$ conjugate topologically mixing maps in $\CH(Y)$. Then $(f\times f',g\times g')\in[m]_{X\times Y}$ for some $m\ge|[f,g]|\cdot|[f',g']|$ and $(f\times f,g\times g)$ has at least $2|[f,g]|^{2}$ conjugacies.
\end{proposition}

\begin{proof}
Note that $f\times f'$ is transitive because $f$ and $f'$ are mixing and that its periodic points are dense because pairs of periodic points are dense. So $f\times f'$ and $g\times g'$ are chaotic and conjugate and $[f\times f',g\times g']$ contains the maps $h\times h'$ with $h\in[f,g]$ and $h'\in[f',g']$ which are pairwise distinct. The last assertion uses in addition the coordinate exchange $\tau(x,y)=(y,x)$ which commutes with $f\times f$ and is not of the form $h\times h'$ and the maps $\tau(h\times h')$ which are pairwise distinct and distinct from the product maps.
\end{proof}

\begin{example}
Let $\CH_{\mathrm{uni}}(I)$ be the space of chaotic unimodal interval maps and $\CH_{\mathrm{cov}}(\Sone)$ the space of chaotic covering maps of the circle both with the uniform topology. We call $\CH_{\mathrm{uni}}(I)\times\CH_{\mathrm{uni}}(I)$ the unimodal square and $\CH_{\mathrm{cov}}(\Sone)\times\CH_{\mathrm{cov}}(\Sone)$ the covering square and we write $[n]$ for the intersection of $[n]_X$ with such a square. In the unimodal square no conjugacy class has interior because entropy is continuous and non-constant on every open set and accordingly $[0]$ is dense there (Theorem~\ref{thm:sets-unimodal} below). In the covering square the classes are open and $[0]$ is not dense (Theorem~\ref{thm:sets-covering}). Whether some conjugacy class has nonempty interior in the full space $\CH(\Sone)$ is not known to us. This is the question whether a small perturbation of a chaotic covering inside $\CH(\Sone)$ can produce turning points and it is the reason why the density of $[0]$ on the circle is left open below.
\end{example}

We now describe the sets $[n]$ completely on three spaces of maps where the conjugacy relation is understood. For a subset $\mathcal M\subseteq\CH(X)$ we write $[n]_{\mathcal M}=[n]_X\cap(\mathcal M\times\mathcal M)$.

For $1<s\le2$ let $\tau_s$ be the unimodal map of constant slope $\pm s$ with $\tau_s(1-1/s)=1$ and $\tau_s(1)=0$ which is $2-s+sx$ on $[0,1-1/s]$ and $s(1-x)$ on $[1-1/s,1]$. For $\sqrt2<s\le2$ it is the core of the tent map of slope $s$ rescaled to $\I$ and it is chaotic by Proposition~\ref{fact:core}.

\begin{lemma}\label{lem:tau-unique}
Let $g$ be a transitive unimodal map of $\I$ of constant slope $\pm s$ whose turning point is a maximum. Then $1<s\le2$ and $g=\tau_s$.
\end{lemma}

\begin{proof}
Let $c$ be the turning point. A transitive map is surjective so $g(c)=1$ and $\min(g(0),g(1))=0$. The slope exceeds $1$ since otherwise the iterates of $g$ would not expand any interval and $g$ could not be transitive by Lemma~\ref{lem:homterval} applied to a lap. If $g(1)=0$ then $g(x)=1-s(x-c)$ on $[c,1]$ gives $c=1-1/s$ and $g(0)=1-sc=2-s\ge0$ gives $s\le2$ and $g=\tau_s$. If $g(1)>0$ then $g(0)=0$ and $g(x)=sx$ on $[0,c]$ with $c=1/s$ and $g(x)=2-sx$ on $[1/s,1]$ and $g(1)=2-s>0$. The interval $J=[2-s,1]$ satisfies $g(J)\subseteq J$ because $2-s\le1/s$ and $g(2-s)=s(2-s)\ge2-s$ for $1<s<2$ while $g$ decreases from $1$ to $2-s$ on $[1/s,1]$. So $J$ is a proper closed invariant interval with nonempty interior and a transitive point entering its interior stays in $J$. This contradiction excludes the second case.
\end{proof}

Lemma~\ref{lem:tau-unique} is a special case of the uniqueness of Parry maps proved by Shultz \cite{Sh07}. The direct argument above suffices for the unimodal case.

\begin{lemma}\label{lem:unimodal-class}
Two chaotic unimodal maps are conjugate if and only if they have the same topological entropy. Every chaotic unimodal map $f$ is conjugate to $\tau_s$ with $s=e^{h(f)}$ and the conjugacy is unique.
\end{lemma}

\begin{proof}
Conjugate maps have the same entropy. Let $f$ be chaotic unimodal with a maximum. By Proposition~\ref{fact:parry} there is an increasing homeomorphism $\varphi$ with $\varphi f\varphi^{-1}$ of constant slope $e^{h(f)}$. This map is transitive and unimodal with a maximum by Lemma~\ref{lem:sym-type}. By Lemma~\ref{lem:tau-unique} it equals $\tau_s$ with $s=e^{h(f)}$. If $f$ has a minimum then $\rho f\rho$ has a maximum and the same entropy and $f$ is conjugate to $\tau_s$ by a decreasing homeomorphism. So two chaotic unimodal maps of equal entropy are both conjugate to the same $\tau_s$. Uniqueness of the conjugacy is Proposition~\ref{prop:parity}.
\end{proof}

\begin{theorem}\label{thm:sets-unimodal}
Let $\mathcal M=\CH_{\mathrm{uni}}(I)$ be the space of chaotic unimodal interval maps. Then $[n]_{\mathcal M}=\emptyset$ for $n\ge2$ and $[1]_{\mathcal M}$ is the set of pairs of equal entropy and it is closed and nowhere dense in $\mathcal M\times\mathcal M$ and $[0]_{\mathcal M}$ is open and dense.
\end{theorem}

\begin{proof}
By Lemma~\ref{lem:unimodal-class} and Proposition~\ref{prop:parity} two chaotic unimodal maps have one conjugacy if they have equal entropy and none otherwise. Entropy is continuous on maps with at most two laps by Proposition~\ref{fact:entropy} so $[1]_{\mathcal M}=\{h(f)=h(g)\}$ is closed. It is nowhere dense: let $(f,g)\in[1]_{\mathcal M}$ with $f=\psi\tau_s\psi^{-1}$ by Lemma~\ref{lem:unimodal-class} and let $s'\in(\sqrt2,2]$ be close to $s$ with $s'\neq s$. Then $f'=\psi\tau_{s'}\psi^{-1}$ is chaotic unimodal with entropy $\log s'\neq\log s$ by Proposition~\ref{fact:parry} and $f'\to f$ as $s'\to s$ since $\tau_{s'}\to\tau_s$ uniformly and conjugation by $\psi$ is continuous. So $(f',g)\in[0]_{\mathcal M}$ is as close to $(f,g)$ as we like and $[0]_{\mathcal M}$ is dense while its complement $[1]_{\mathcal M}$ is closed with empty interior.
\end{proof}

\begin{theorem}\label{thm:sets-covering}
Let $\mathcal M=\CH_{\mathrm{cov}}(\Sone)$ be the space of chaotic covering maps of the circle. Then $[m]_{\mathcal M}\neq\emptyset$ exactly for $m=0$ and for $m=2|d-1|$ with $|d|\ge2$. Every nonempty $[m]_{\mathcal M}$ is open and closed in $\mathcal M\times\mathcal M$ and none of them is dense.
\end{theorem}

\begin{proof}
By Proposition~\ref{prop:coverings} two chaotic coverings are conjugate if and only if they have the same degree and then there are exactly $2|d-1|$ conjugacies. The degree is locally constant on $C(\Sone,\Sone)$ and so each $\CH_{\mathrm{cov},d}(\Sone)$ is open and closed in $\mathcal M$. The squares are therefore open and closed. The equation $2|d-1|=m$ has the solutions $d=1\pm m/2$ for even $m\ge2$ and none otherwise.
\end{proof}

For piecewise monotone circle maps with turning points we do not have a complete description but Theorem~\ref{thm:degree} gives strong restrictions.

\begin{proposition}\label{prop:sets-circle}
Let $\mathcal M$ be the set of piecewise monotone chaotic circle maps with turning points. Then $[m]_{\mathcal M}\neq\emptyset$ for every $m\ge0$. For $m\ge3$ the set $[m]_{\mathcal M}$ is not dense in $\mathcal M\times\mathcal M$ and its closure is disjoint from the open set of pairs $(f,g)$ in which $f$ has degree $2$. More precisely for $m\ge1$ the set $[m]_{\mathcal M}$ is contained in the set of pairs $(f,g)$ of a common degree $d$ with $d=1$ or $m\in\{k,2k: k\mid d-1\}$.
\end{proposition}

\begin{proof}
Non-emptiness is Corollary~\ref{cor:degree-count}. Conjugate maps have the same degree and by Theorem~\ref{thm:degree} the order of the centraliser of a map of degree $d\neq1$ lies in $\{k,2k: k\mid d-1\}$. For $d=2$ this set is $\{1,2\}$. The set of pairs in which $f$ has degree $2$ is open since the degree is locally constant. So for $m\ge3$ the set $[m]_{\mathcal M}$ misses this open set and is not dense.
\end{proof}

\begin{remark}
Whether $[0]$ or $[1]$ or $[2]$ is dense in the square of the space of piecewise monotone chaotic circle maps and whether $[0]$ is dense in the square of the space of piecewise monotone chaotic interval maps are questions that we leave open. Both would follow from the statement that every piecewise monotone chaotic map is a uniform limit of chaotic maps with a different number of turning points and we do not know whether this is true. On the squares of the spaces $\CH_{\mathrm{uni}}(I)$ and $\CH_{\mathrm{cov}}(\Sone)$ the theorems above answer every such question. In particular $[0]$ is dense in the unimodal square but not in the covering square.
\end{remark}

\begin{proposition}\label{prop:sets-iterates}
Let $X$ be a compact metric space and $m\ge1$. If $(f,g)\in[n]_X$ with $n\ge1$ and $f^{m}\in\CH(X)$ then $(f^{m},g^{m})\in[k]_X$ for some $k\ge n$ and $(f^{m},g^{m})\in[\infty]_X$ whenever $(f,g)\in[\infty]_X$. A pair in $[0]_X$ may have iterates in $[k]_X$ with $k\ge1$.
\end{proposition}

\begin{lemma}\label{lem:infinity-basic}
$[\infty]_X$ contains every pair of conjugate chaotic homeomorphisms. If $f$ is positively expansive or an expansive homeomorphism then $(f,g)\in[\infty]_X$ means that $[f,g]$ is countably infinite.
\end{lemma}

\begin{proof}
A conjugacy from $f$ to $g$ is a conjugacy from $f^{m}$ to $g^{m}$ so $[f,g]\subseteq[f^{m},g^{m}]$ and $g^{m}$ is chaotic as a conjugate of $f^{m}$. For the second assertion consider $T_3$ and $1-T_3$. They are not conjugate: a conjugacy $h$ maps laps to laps and if $h$ is increasing it preserves the orientation pattern $(+,-,+)$ of $T_3$ while $1-T_3$ has pattern $(-,+,-)$ and if $h$ is decreasing it reverses the order of the laps and keeps their orientations since $h(1-T_3)h^{-1}$ is the composite of two decreasing maps and one monotone map on each lap so again the patterns would agree. On the other hand $(1-T_3)^{2}=T_3^{2}$ because $T_3(1-x)=1-T_3(x)$ by Proposition~\ref{prop:parity} and $T_3^{2}$ is full-branch with nine laps and commutes with $\rho$ so $(T_3^{2},(1-T_3)^{2})\in[2]_I$ by Theorem~\ref{thm:interval-sym} while $(T_3,1-T_3)\in[0]_I$. \end{proof}

\begin{proof}[Proof of Lemma~\ref{lem:infinity-basic}]
Lemma~\ref{lem:homeo-infinite} gives $|[f,g]|=\infty$ for conjugate chaotic homeomorphisms and Lemma~\ref{lem:expansive-countable} gives countability for expansive maps.
\end{proof}

\begin{example}\label{ex:infinity}
On the interval and the circle there are no chaotic homeomorphisms and $[\infty]$ is empty on the squares of the spaces of chaotic unimodal maps and circle coverings by Theorems~\ref{thm:sets-unimodal} and~\ref{thm:sets-covering}. Whether $[\infty]_I$ is empty is the question left open in Theorem~\ref{thm:interval-count}. On the Cantor set $\Sigma_2$ the sets $[\infty]$ and $[2]$ and $[0]$ are nonempty: the two-sided full shift is an expansive chaotic homeomorphism so $(\sigma,\sigma)\in[\infty]$ with $[\sigma,\sigma]$ countably infinite; the one-sided full $2$-shift $\sigma^{+}$ on $\Sigma_2^{+}\cong\Sigma_2$ has exactly two symmetries by Proposition~\ref{fact:hedlund} so $(\sigma^{+},\sigma^{+})\in[2]$; and $(\sigma,\sigma^{+})\in[0]$ since one map is invertible and the other is not. By Proposition~\ref{prop:sets-products} the product of $(\sigma,\sigma)$ with any pair of conjugate mixing chaotic maps on any $Y$ lies in $[\infty]_{\Sigma_2\times Y}$.
\end{example}

The conjugation action of $\HX(X)$ on $\CH(X)$ is called topologically transitive if any two nonempty open subsets $U,V$ of $\CH(X)$ contain conjugate maps.

\begin{proposition}\label{prop:E-dense}
Let $X$ be a compact metric space. The relation $E_X=\bigcup_{n\ge1}[n]_X\cup[\infty]_X$ is dense in $\CH(X)\times\CH(X)$ if and only if the conjugation action on $\CH(X)$ is topologically transitive. If some $[n]_X$ with $n\ge1$ or $[\infty]_X$ is dense then the action is topologically transitive.
\end{proposition}

\begin{proposition}\label{prop:invariant-dense}
Let $X$ be a compact metric space and let $\varphi\colon\CH(X)\to\R$ be continuous and constant on conjugacy classes and non-constant on every nonempty open set. Then $E_X$ and all $[n]_X$ with $n\ge1$ and $[\infty]_X$ are nowhere dense in $\CH(X)\times\CH(X)$ and $[0]_X$ contains the dense open set $\{(f,g):\varphi(f)\neq\varphi(g)\}$.
\end{proposition}

\begin{proof}
$E_X$ meets $U\times V$ if and only if $U$ and $V$ contain conjugate maps. This is the first assertion and the second follows since $[n]_X\subseteq E_X$. \end{proof}

\begin{proof}[Proof of Proposition~\ref{prop:invariant-dense}]
Note that $E_X\subseteq\{(f,g):\varphi(f)=\varphi(g)\}$ which is closed and has empty interior since $\varphi$ is non-constant on $U\times V$ in the first variable. A subset of a closed nowhere dense set is nowhere dense. The complement of that closed set is open and dense and lies in $[0]_X$.
\end{proof}

\begin{example}
On $\CH_{\mathrm{uni}}(I)$ the entropy is such a function $\varphi$ by Proposition~\ref{fact:entropy} and the proof of Theorem~\ref{thm:sets-unimodal} and we recover that theorem. On the space of piecewise monotone chaotic interval maps with at most $N$ laps the entropy is continuous by Proposition~\ref{fact:entropy} and constant on classes. Whether it is non-constant on every nonempty open subset of this space is not known to us in this generality although it is so on the unimodal part. On the circle the degree is a continuous conjugacy invariant that is locally constant and so Proposition~\ref{prop:E-dense} gives only that $E_{\Sone}$ is not dense which is Theorem~\ref{thm:sets-covering} for coverings.
\end{example}

For the Baire category of the sets $[n]_X$ we use the theorem of Kuratowski and Ulam which is the last assertion of Proposition~\ref{fact:dst}. It needs a Polish square and we therefore assume that $\CH(X)$ is a $G_\delta$ subset of $C(X,X)$. This holds for $X=\I$ since on the interval transitivity is equivalent to Devaney chaos by Proposition~\ref{fact:core} and transitivity is a $G_\delta$ condition.

\begin{theorem}\label{thm:sets-baire}
Let $X$ be a compact metric space such that $\CH(X)$ is a $G_\delta$ in $C(X,X)$. Then $E_X$ and all $[n]_X$ have the Baire property in $\CH(X)\times\CH(X)$ and $E_X$ is meagre if and only if the set of $f\in\CH(X)$ whose class $[f]$ is meagre in $\CH(X)$ is comeagre.
\end{theorem}

\begin{corollary}\label{cor:sets-baire}
In the situation of Theorem~\ref{thm:sets-baire} if $E_X$ is meagre then $[0]_X$ is comeagre and dense and every $[n]_X$ with $n\ge1$ and $[\infty]_X$ is meagre. If the orbit map of $f$ is open onto $[f]$ then $[f]$ is meagre in $\CH(X)$ if and only if the closure of $[f]$ in $\CH(X)$ has empty interior.
\end{corollary}

\begin{proof}
Analytic subsets of a Polish space have the Baire property by Proposition~\ref{fact:dst} and so do differences and complements of such sets. By the Kuratowski--Ulam theorem a subset $A$ with the Baire property of the product of two Polish spaces is meagre if and only if the set of first coordinates $f$ whose section $A_f$ is meagre is comeagre. The section of $E_X$ at $f$ is $[f]$. This gives the equivalence.
\end{proof}

\begin{proof}[Proof of Corollary~\ref{cor:sets-baire}]
The consequences hold since $[0]_X$ is the complement of $E_X$ and the other sets are subsets of $E_X$. If the orbit map is open then $[f]$ is a $G_\delta$ in $C(X,X)$ by Proposition~\ref{fact:effros} and a $G_\delta$ subset of a Polish space that is dense in its closure is comeagre in its closure. So $[f]$ is meagre in $\CH(X)$ if and only if its closure is nowhere dense if and only if the closure has empty interior.
\end{proof}

\begin{example}
In $\CH_{\mathrm{uni}}(I)$ every conjugacy class is closed and nowhere dense by the proof of Theorem~\ref{thm:sets-unimodal}. The space $\CH_{\mathrm{uni}}(I)$ is a $G_\delta$ in $C(I,I)$ because it is the intersection of the $G_\delta$ set of transitive maps with the set of unimodal maps which is the difference of two closed sets; it is the set of maps with at most two laps which is closed minus the set of monotone maps which is closed. So Theorem~\ref{thm:sets-baire} applies to $\CH_{\mathrm{uni}}(I)$ in place of $\CH(X)$ with the same proof and $[0]$ is comeagre in the unimodal square. Whether every conjugacy class is meagre in the full space $\CH(I)$ and hence whether $[0]_I$ is comeagre in $\CH(I)^{2}$ we leave open.
\end{example}

\medskip\noindent\textbf{Spaces on which every number occurs.}\quad

We say that every number occurs on $X$ if $[n]_X\neq\emptyset$ for every $n\ge1$. By Proposition~\ref{prop:finite-subgroup} this requires that $\HX(X)$ contains finite subgroups of every order. The freeness of the action of $C(f)$ on transitive points in Lemma~\ref{lem:free} sharpens this.

\begin{lemma}\label{lem:free-necessary}
If $[n]_X\neq\emptyset$ for a compact metric space $X$ and a finite $n\ge1$ then $\HX(X)$ contains a subgroup $G$ of order $n$ such that every nontrivial element of $G$ has a nowhere dense set of fixed points.
\end{lemma}

\begin{proof}
Let $(f,g)\in[n]_X$. Then $|[f,g]|=n\ge1$ so $g$ is conjugate to $f$ and by Proposition~\ref{prop:finite-subgroup} the set $[f,g]$ is a coset of $C(f)$ and $|C(f)|=n$. Put $G=C(f)$ which is a subgroup of $\HX(X)$ of order $n$. Let $c\in G$ with $c\neq\id$ and let $R=\{y\in X:c(y)=y\}$ be its fixed point set. The set $R$ is closed because it is the preimage of the diagonal of $X\times X$ under the continuous map $y\mapsto(c(y),y)$. Let $D$ be the set of transitive points of $f$. By Proposition~\ref{fact:baire} the set $D$ is dense in $X$. By Lemma~\ref{lem:free} the symmetry $c$ fixes no point of $D$ so $R\cap D=\emptyset$. Suppose that $R$ had nonempty interior $U$. Then $U$ is a nonempty open set disjoint from the dense set $D$ which is impossible. So $R$ is a closed set with empty interior and such a set is nowhere dense by definition.
\end{proof}

For finite graphs this condition decides the question completely. A finite graph is a compact connected space homeomorphic to a finite one-dimensional simplicial complex. Its branch points are the points whose complement has locally more than two components and its end points are those with locally one component. A finite graph without branch points and end points is a circle.

\begin{theorem}\label{thm:graphs}
Let $X$ be a finite graph. Then every number occurs on $X$ if and only if $X$ is homeomorphic to the circle. If $X$ is not a circle then there is a constant $M(X)$ such that every finite subgroup of $\HX(X)$ has order at most $M(X)$ and hence $[n]_X=\emptyset$ for $n>M(X)$.
\end{theorem}

\begin{proof}
For the circle every number occurs by Theorem~\ref{thm:circle-all-n}. Let $X$ be a finite graph that is not a circle and let $B$ be the finite set of its branch points and end points. Then $B\neq\emptyset$. Let $E$ be the finite set of components of $X\setminus B$. Each component is an open arc whose closure is an arc with end points in $B$ or a circle meeting $B$ in one point. A homeomorphism $h$ of $X$ permutes $B$ since the local number of components is a topological invariant and it permutes $E$. Let $k=|B|!\cdot|E|!$. Then $h^{k}$ fixes every point of $B$ and maps every component of $X\setminus B$ onto itself. On a component whose closure is an arc with two distinct end points in $B$ the map $h^{k}$ is a homeomorphism of the arc fixing both end points and hence increasing. On a component whose closure is a circle meeting $B$ in a single point $b$ the map $h^{2k}$ is a homeomorphism of that circle fixing $b$ and preserving the orientation of the circle since $h^{k}$ either preserves it or reverses it. Cutting the circle at $b$ this is an increasing homeomorphism of an arc fixing its end points. So $h^{2k}$ is an increasing homeomorphism on every edge. If $h$ has finite order then so does $h^{2k}$ and by Lemma~\ref{lem:finite-order} an increasing homeomorphism of an arc of finite order is the identity. Hence $h^{2k}=\id$ and the order of $h$ divides $2k$. A finite subgroup of $\HX(X)$ thus has exponent dividing $2k$. Its order is bounded because it embeds into the group of permutations of $B\cup E$ times the group of orientation choices on the edges: an element of finite order that fixes $B$ pointwise and every edge setwise with its orientation is the identity by the argument just given. So $|G|\le|B|!\cdot|E|!\cdot2^{|E|}=:M(X)$. By Proposition~\ref{prop:finite-subgroup} $[n]_X=\emptyset$ for $n>M(X)$.
\end{proof}

\begin{example}\label{ex:figure-eight}
Let $X$ be the figure eight. It is the union of two circles $A$ and $B$ that meet in exactly one point $b$ and it is a finite graph: it is the underlying space of the one-dimensional simplicial complex with the three vertices $b$ and $a\in A\setminus\{b\}$ and $a'\in B\setminus\{b\}$ and the four edges joining $b$ to $a$ twice and $b$ to $a'$ twice. It is not a circle because the complement of $b$ has two components while the complement of every point of a circle is connected. The point $b$ is the only branch point and there are no end points. We show that
\[
[n]_X=\emptyset\qquad\text{for every finite }n\notin\{0,1,2,4,8\}
\]
so that in particular $[3]_X=[5]_X=[6]_X=[7]_X=\emptyset$ and $[n]_X=\emptyset$ for all $n\ge9$.

Let $G$ be a finite subgroup of $\HX(X)$. Every $h\in G$ fixes $b$ since $b$ is the only point whose complement is disconnected. So $h$ permutes the two components $A\setminus\{b\}$ and $B\setminus\{b\}$ of $X\setminus\{b\}$ and hence the two circles $A$ and $B$. Fix an orientation of $A$ and of $B$. For $h\in G$ let $\pi(h)\in\operatorname{Sym}\{A,B\}$ be the induced permutation of the two circles and let $\varepsilon_A(h)\in\{1,-1\}$ be $1$ if $h$ maps $A$ onto $\pi(h)(A)$ preserving the chosen orientations and $-1$ otherwise and define $\varepsilon_B(h)$ in the same way. The assignment $h\mapsto(\pi(h),\varepsilon_A(h),\varepsilon_B(h))$ is a homomorphism of $G$ into the group $\Z_2\wr\operatorname{Sym}\{A,B\}$ of order $2!\cdot2^{2}=8$ which is the dihedral group of order $8$. The homomorphism is injective. Indeed let $h$ be in its kernel. Then $h$ maps $A$ onto $A$ preserving orientation and fixes $b$. Cutting $A$ at $b$ turns $h|_A$ into an increasing homeomorphism of a closed interval and this homeomorphism has finite order because $h$ does. By Lemma~\ref{lem:finite-order} it is the identity. The same holds on $B$ and so $h=\id$. Hence $G$ is isomorphic to a subgroup of a group of order $8$ and $|G|\in\{1,2,4,8\}$ by Lagrange's theorem.

Now let $n\ge1$ be finite with $[n]_X\neq\emptyset$ and let $(f,g)\in[n]_X$. By Corollary~\ref{cor:finite-subgroup} the centraliser $C(f)$ is a finite subgroup of $\HX(X)$ of order $n$ and so $n\in\{1,2,4,8\}$. This proves the claim. The bound $8$ is attained by the group of isometries of $X$ generated by the reflection of $A$ fixing $b$ and the reflection of $B$ fixing $b$ and the isometry exchanging $A$ and $B$ so the constant $M(X)=1!\cdot2!\cdot2^{2}=8$ of Theorem~\ref{thm:graphs} is sharp for the figure eight. 
\end{example}
\begin{example}
For the interval $M=2$ which is Theorem~\ref{thm:interval-count}. For the $n$-od with $n\ge3$ the group $\HX(X_n)$ has the finite subgroups of the symmetric group $S_n$ acting by permuting arms and nothing else of finite order since the arms are fixed setwise by any element that fixes them as a set and the end points are fixed. So $[m]_{X_n}=\emptyset$ for $m>n!$ and in particular not every number occurs on $X_n$ although $n$ does by Proposition~\ref{prop:nod}. 
\end{example}

\begin{proposition}\label{prop:surfaces}
Let $S$ be a closed orientable surface of genus $g\ge2$. Then $[n]_S=\emptyset$ for all $n>84(g-1)$ and so not every number occurs on $S$. On the sphere, the torus, the closed disk and the annulus the homeomorphism group contains for every $n\ge1$ a cyclic subgroup of order $n$ whose nontrivial elements have nowhere dense fixed point sets so the necessary condition of Lemma~\ref{lem:free-necessary} is satisfied for every $n$ on these four spaces.
\end{proposition}

\begin{proof}
Let $n>84(g-1)$ and suppose $[n]_S\neq\emptyset$. By Corollary~\ref{cor:finite-subgroup} the group $\HX(S)$ contains a finite subgroup of order $n$. By Proposition~\ref{fact:hurwitz} every finite subgroup of $\HX(S)$ has order at most $84(g-1)$. This contradiction proves the first assertion. For the second assertion the rotation by the angle $2\pi/n$ about an axis of the sphere generates a cyclic group of order $n$ whose nontrivial elements fix exactly the two poles. The rotation by $2\pi/n$ about the centre of the closed disk fixes only the centre and the rotation by $2\pi/n$ of the annulus $\Sone\times[0,1]$ in the first coordinate fixes no point. The translation of the torus $\R^{2}/\Z^{2}$ by $(1/n,0)$ generates a cyclic group of order $n$ whose nontrivial elements fix no point. A finite set and the empty set are nowhere dense in these spaces.
\end{proof}

\begin{remark}
Among finite graphs the circle is therefore the only space on which every number occurs and among closed orientable surfaces only the sphere and the torus can have this property. Whether they do is the question whether for every $n$ there is a chaotic map of the sphere or of the torus whose centraliser is exactly cyclic of order $n$. The lifting method of Section~\ref{sec:circle} suggests candidates such as the lifts of a rigid chaotic map through the $n$-fold cyclic coverings of the torus but the descent of symmetries which on the circle rested on the cyclic structure of $C^{+}(f)$ is not available and we leave this open. More generally a characterisation of all compact metric spaces on which every number occurs would require a description of the finite subgroups of their homeomorphism groups together with a realisation theorem for centralisers of chaotic maps and both parts are out of reach in this generality. Lemma~\ref{lem:free-necessary} and Theorem~\ref{thm:graphs} show what the necessary condition amounts to in low dimension.
\end{remark}
\section*{Acknowledgements}
The first author thanks Rajagiri School of Engineering and Technology, Kerala, India for the support provided for research. The first author acknowledge the financial support provided by University Grants Commission, India for the research programme. The second author thanks Muthoot Institute of Technology and Science, Kochi, Kerala, India for the facilities provided to conduct research. 

\section*{Declarations}
\noindent\textbf{Conflict of interest.} The authors declare that they have no conflict of interest.\\

\end{document}